\documentclass[11pt,reqno]{amsart}
\usepackage[T1]{fontenc}
\usepackage{lmodern}
\usepackage{microtype}
\usepackage[a4paper,hmargin=26mm,vmargin=25mm]{geometry}
\usepackage{amsmath,amssymb,amsthm,mathtools,xcolor}
\usepackage{tikz}
\usepackage{float}
\usetikzlibrary{fadings}
\definecolor{linkblue}{RGB}{22,65,106}
\usepackage[colorlinks=true,allcolors=linkblue]{hyperref}
\hypersetup{bookmarksdepth=1,pdftitle={Classification of gradient shrinking Ricci solitons with positive isotropic curvature},
 pdfsubject={Classification of shrinking Ricci solitons with positive isotropic curvature via pinching cones and steady soliton limits},
 pdfkeywords={Shrinking Ricci solitons, steady Ricci solitons, positive isotropic curvature, pinching cones}}
\numberwithin{equation}{section}

\newtheorem{theorem}{Theorem}[section]
\newtheorem{proposition}[theorem]{Proposition}
\newtheorem{lemma}[theorem]{Lemma}

\theoremstyle{definition}
\newtheorem{definition}[theorem]{Definition}
\theoremstyle{remark}
\newtheorem{remark}[theorem]{Remark}

\DeclareMathOperator{\scal}{scal}
\newcommand{\Ric}{\operatorname{Ric}}
\newcommand{\tr}{\operatorname{tr}}
\newcommand{\vol}{\operatorname{Vol}}
\newcommand{\inj}{\operatorname{inj}}
\newcommand{\Id}{\mathrm{id}}
\newcommand{\RR}{\mathbb R}
\newcommand{\SSph}{\mathbb S}
\newcommand{\dd}{\,\mathrm d}
\newcommand{\ang}[2]{\langle #1,#2\rangle}

\title[Classification of shrinking Ricci solitons with PIC]{Classification of gradient shrinking Ricci solitons with positive isotropic curvature}
\author{Yiyan Xu}
\address{School of Mathematics, Nanjing University, 22 Hankou Road, Nanjing, China}
\email{xuyiyan@nju.edu.cn}
\thanks{The author was supported by the National Natural Science Foundation of China (Grant Nos. 11501285 and 12571218).}
\date{\today}
\keywords{Ricci solitons, positive isotropic curvature, pinching cones}
\subjclass[2020]{Primary 53E20; Secondary 53C21, 53C20}

\begin{document}
\raggedbottom

\begin{abstract}
We prove that every complete gradient shrinking Ricci soliton of dimension at least five with positive isotropic curvature has uniformly positive isotropic curvature and hence, by the classification of Brendle--Tsiamis, is isometric to a quotient of a round sphere or a round cylinder. The key is to show that the curvature operators at all points of the soliton lie in a single member of the Brendle--Tsiamis family of pinching cones with positive parameter. 
We argue by contradiction. If no such cone exists, we obtain a complete noncollapsed
gradient steady Ricci soliton by blowing up at a sequence
of contact points escaping to infinity. At the basepoint of the limiting soliton, there is an orthonormal four-frame of zero isotropic curvature whose span carries the entire trace of the Ricci tensor. The universal cover then splits off a four-dimensional
noncollapsed steady soliton with a four-frame of zero
isotropic curvature, contradicting the classification
of Cao--Xie.
\end{abstract}
\maketitle

	\section{Introduction}
	
	Positive isotropic curvature (PIC) is a natural curvature condition on Riemannian manifolds of dimension at least four. Micallef--Moore \cite{MicallefMoore} introduced this condition in their study of minimal two-spheres and proved that every compact simply connected manifold with PIC is homeomorphic to a sphere.

	To classify such manifolds up to diffeomorphism, Hamilton \cite{HamiltonPIC} proposed an approach based on Ricci flow. A key ingredient in this approach is the preservation of nonnegative isotropic curvature under Ricci flow. This was proved by Hamilton \cite{HamiltonPIC} in dimension four and independently by Brendle--Schoen \cite{BrendleSchoenPreservation} and Nguyen \cite{Nguyen} in higher dimensions. As the flow evolves, however, the curvature may become unbounded in finite time, forming a singularity. Controlling the geometry near singularities requires curvature pinching estimates. Using the decomposition of the curvature operator in dimension four, Hamilton established pinching estimates in regions of high curvature and introduced Ricci flow with surgery in this setting. Chen--Zhu \cite{ChenZhuSurgery} developed the surgery construction under the assumption that there are no essential incompressible space forms. Later, Chen--Tang--Zhu \cite{ChenTangZhu} completed the classification of compact four-manifolds with PIC.
	
	In higher dimensions, the study of the geometry near singularities also relies on curvature pinching estimates. For $n\geq12$, Brendle \cite{BrendleSurgery} established a pinching estimate that forces the curvature in regions of high curvature, once normalized by the scalar curvature, to lie arbitrarily close to the weak $\mathrm{PIC}_2$ cone. This estimate is a higher-dimensional analogue of the three-dimensional Hamilton--Ivey estimate and plays a key role in the proof of the canonical neighborhood theorem. Using this estimate, Brendle determined the connected sum decomposition of compact manifolds with PIC containing no nontrivial incompressible space forms of dimension $n-1$. Zhengnan Chen \cite{ChenCones} extended this classification to $n\geq9$, and Cho \cite{ChoCones} treated dimension eight. More recently, Brendle--Tsiamis  \cite{BT} constructed pinching cones for every $n\geq5$ and obtained the classification under the same incompressibility assumption.
	
The study of the geometry of Ricci flow singularities also leads to the classification problem for gradient Ricci solitons.  A Riemannian manifold $(M,g)$ is called a gradient Ricci soliton if there exist a smooth function $f$ and a constant $\lambda$ such that
	\begin{equation}\label{eq:gradient-soliton}
		\Ric+\nabla^2 f=\lambda g.
	\end{equation}
The soliton is called shrinking, steady, or expanding if $\lambda>0$, $\lambda=0$, or $\lambda<0$, respectively. After a constant rescaling of the metric, we may take $\lambda=\frac{1}{2},\,0,\,-\frac{1}{2}$, respectively. Following the work of Perelman and Naber \cite{PerelmanEntropy,NaberTypeI}, Enders--M\"uller--Topping \cite[Theorem~1.4]{EMT11} proved that pointed parabolic blow-up limits at Type I singular points of a Ricci flow are nonflat gradient shrinking solitons. If the original flow has PIC, then its smooth blow-up limits have nonnegative isotropic curvature. In this paper we study the isometry types of complete gradient shrinking Ricci solitons with PIC.
	
	In dimension four, Li--Ni--Wang \cite{LNW} classified complete gradient shrinking Ricci solitons with PIC. Naff \cite[Theorems~1.1 and~1.4]{Naff} proved that for $n\geq5$, PIC together with weak $\mathrm{PIC}_2$ suffices for the same classification, whereas for $n\geq12$, uniform PIC alone suffices. Uniform PIC requires a uniform positive lower bound for the ratio of the minimum isotropic curvature to the scalar curvature at every point.
	On a compact manifold, pointwise PIC implies uniform PIC. Under the assumption of uniform PIC, Zhengnan Chen \cite{ZChen} obtained the classification for $n\geq9$, and Brendle--Tsiamis \cite{BT} extended the result to all dimensions $n\geq4$.
	
	We use the first family of pinching cones constructed by Brendle--Tsiamis \cite{BT} and its invariance to prove by contradiction that pointwise PIC implies uniform PIC. We then apply their classification theorem under uniform PIC. 
	
	\begin{theorem}\label{thm:main}
		Let $(M^n,g,f)$ be a connected complete gradient shrinking Ricci soliton with positive isotropic curvature, where $n\geq5$. Then $M$ is isometric to a quotient of the round sphere $\SSph^n$ or of the round cylinder $\SSph^{n-1}\times\RR$.
	\end{theorem}

	In particular, our main theorem \ref{thm:main} gives an affirmative answer to the question raised by Naff immediately after Theorem 1.4 in \cite{Naff}, and completes the classification of gradient shrinking Ricci solitons with PIC in all dimensions $n\geq4$, in conjunction with the four-dimensional result of Li--Ni--Wang  \cite{LNW}. 

\subsection{Outline of the proof}

	The key step is to show that on a complete gradient shrinking Ricci soliton of dimension at least five, pointwise PIC implies uniform PIC (Proposition~\ref{prop:uniform-pic}). In the compact case this follows immediately from continuity and compactness. In the noncompact case we argue by contradiction. By Lemma~\ref{lem:ric2}, which follows from the work of Li--Ni, the Ricci tensor is two-positive. Thus the curvature operator of the shrinking soliton at every point lies in the interior of the initial cone defined by weak PIC and two-nonnegativity of the Ricci tensor (Proposition~\ref{prop:pointwise-interior}).

	Brendle--Tsiamis constructed a one-parameter family of pinching cones by deforming this initial cone inward. Each of these cones is transversally invariant under the Hamilton ODE. By Propositions~\ref{prop:cone-compact-entry} and~\ref{prop:cone-pic-gap}, every compact subset of the interior of the initial cone lies in the pinching cones for all sufficiently small positive parameters, while each pinching cone with a fixed positive parameter provides a uniform PIC bound. If uniform PIC fails, no single pinching cone with positive parameter contains the curvature operators of the shrinking soliton at all points. Using an exponential barrier and the maximum principle, we select a sequence of contact points escaping to infinity and show that the scalar curvature at these points tends to infinity (see Lemmas~\ref{lem:barrier-contacts} and~\ref{lem:cone-contacts}).

	Rescaling the metric by the scalar curvature at each contact point and passing to a subsequence, we obtain a complete noncollapsed gradient steady Ricci soliton. An estimate for the inward normals at the contact points allows us to select an orthonormal four-frame with zero isotropic curvature at the basepoint of the limit soliton and to estimate the trace of the Ricci tensor on the four-plane it spans. We then let the barrier exponent tend to one and use a diagonal argument to obtain a steady soliton with a four-frame at the basepoint that has zero isotropic curvature and whose span carries the entire trace of the Ricci tensor (Proposition~\ref{prop:final-limit}).

	Under this equality condition, Lemma~\ref{lem:equality-splitting} shows that the limit soliton has nonnegative sectional curvature and that its universal cover splits isometrically as a product with a Euclidean factor. We thus obtain a four-dimensional noncollapsed steady Ricci soliton factor to which the lifted four-frame is tangent, in contradiction to the classification of Cao--Xie (see the proof of Proposition~\ref{prop:exclude}). Hence pointwise PIC implies uniform PIC, and the main theorem follows from the classification of Brendle--Tsiamis under uniform PIC (Lemma~\ref{lem:bt-shrinker-classification}).

	\medskip

\textbf{The paper is organized as follows.}
	In Section~\ref{sec:prelim}, we introduce the curvature
	conventions and pinching cones and recall some basic
	properties of gradient Ricci solitons.
	In Section~\ref{sec:contacts}, we construct a steady soliton
	as a blow-up limit under the assumption that the global
	pinching condition fails.
	In Section~\ref{sec:steady-analysis}, we rule out this limit
	by a splitting argument and complete the proof of the main theorem.

	\section{Preliminaries}\label{sec:prelim}
	
	We first fix our curvature conventions, use two-positivity of the Ricci tensor to identify the initial cone, and explain how the pinching cones of Brendle--Tsiamis provide a uniform PIC bound. We then collect the soliton identities and potential estimates used to analyze the contact points and their blow-up limits. Throughout the paper we take $\lambda=\frac{1}{2}$ in \eqref{eq:gradient-soliton} for shrinking solitons.

\subsection{Curvature conditions and the Hamilton ODE}
Following B\"ohm--Wilking \cite{BoehmWilking}, we identify $\Lambda^2\mathbb R^n$ with $\mathfrak{so}(n)$ and use the inner product $\ang{A}{B}=-\frac{1}{2}\tr(AB)$. For an orthonormal basis $\{e_i\}$, the bivectors $\{e_i\wedge e_j:i<j\}$ form an orthonormal basis of the space of bivectors. The components of the curvature operator and the curvature tensor are related by
\begin{equation}\label{eq:curvature-operator-components}
	\ang{R(e_i\wedge e_j)}{e_k\wedge e_l}=R_{ijkl}
\end{equation}
and we write $S^2(\mathfrak{so}(n))$ for the space of self-adjoint operators and $S_B^2(\mathfrak{so}(n))$ for its subspace of operators satisfying the first Bianchi identity. Following the author's convention in \cite{Xu}, we equip $S^2(\mathfrak{so}(n))$ with the Hilbert--Schmidt inner product and its induced norm
\[
	\ang{R}{S}:=\sum_{i<j}\ang{R(e_i\wedge e_j)}{S(e_i\wedge e_j)}
	=\frac{1}{4}\sum_{i,j,k,l}R_{ijkl}S_{ijkl},\qquad |R|^2=\ang{R}{R}.
\]
All balls and inward normals in the space of curvature operators are understood with respect to this inner product. We denote the identity on bivectors by $I$ and write $R_g$ for the curvature operator when the metric needs to be specified. For a curvature operator, the Ricci contraction and the scalar curvature are defined by
\begin{equation}\label{eq:curvature-contractions}
	\Ric(R)_{ij}=\sum_p R_{ipjp},\qquad
	\scal(R)=\tr_g\Ric(R).
\end{equation}

Following Brendle--Tsiamis \cite{BT}, we define the curvature conditions for arbitrary self-adjoint operators. Given $R\in S^2(\mathfrak{so}(n))$ and an orthonormal four-frame $F=\{e_1,e_2,e_3,e_4\}$, extend $R$ complex linearly and the inner product on bivectors complex bilinearly. For $\lambda,\mu\in[0,1]$, set $\zeta=(e_1+\mathrm i\mu e_2)\wedge(e_3+\mathrm i\lambda e_4)$ and write
\begin{equation}\label{eq:operator-pic}
\begin{aligned}
 Z_{\lambda,\mu}(R;F)&=\ang{R\zeta}{\bar\zeta}\\
 &=R_{1313}+\lambda^2R_{1414}+\mu^2R_{2323}
   +\lambda^2\mu^2R_{2424}+2\lambda\mu(R_{1342}+R_{1423}).
\end{aligned}
\end{equation}
When $R\in S_B^2(\mathfrak{so}(n))$, the first Bianchi identity implies $R_{1342}+R_{1423}=-R_{1234}$, so \eqref{eq:operator-pic} reduces to
\begin{equation}\label{eq:J}
  Z_{\lambda,\mu}(R;F)=R_{1313}+\lambda^2R_{1414}+\mu^2R_{2323}
    +\lambda^2\mu^2R_{2424}-2\lambda\mu R_{1234}.
\end{equation}
Compactness of the space of orthonormal four-frames allows us to define
\begin{equation}\label{eq:minimal-isotropic-curvature}
	Z_{\lambda,\mu}(R)=\min_F Z_{\lambda,\mu}(R;F).
\end{equation}
In particular, for an algebraic curvature operator $R$, the isotropic curvature of $F$ is
\begin{equation}\label{eq:intro-pic}
	Z_{1,1}(R;F)=R_{1313}+R_{1414}+R_{2323}+R_{2424}-2R_{1234}.
\end{equation}
The conditions $Z_{1,1}(R)\geq0$ and $Z_{1,1}(R)>0$ are called weak PIC and PIC, respectively.
We say that $R$ is weakly $\mathrm{PIC}_1$ if $Z_{\lambda,1}(R)\geq0$ for all $\lambda\in[0,1]$. Similarly, $R$ is weakly $\mathrm{PIC}_2$ if $Z_{\lambda,\mu}(R)\geq0$ for all $\lambda,\mu\in[0,1]$. Requiring strict inequalities in these last two conditions defines $\mathrm{PIC}_1$ and $\mathrm{PIC}_2$, respectively. We denote the closed convex cones determined by the three weak curvature conditions by $C_{\mathrm{PIC}}$, $C_{\mathrm{PIC}_1}$, and $C_{\mathrm{PIC}_2}$, respectively.

For a general  operator $R\in S^2(\mathfrak{so}(n))$, all these curvature conditions are understood in the sense of \eqref{eq:operator-pic}. When the first Bianchi identity holds, one may equivalently use \eqref{eq:J}.

For algebraic curvature operators, weak $\mathrm{PIC}_1$ is equivalent to weak PIC on the product with $\RR$ \cite[Proposition~4]{BrendleConvergence}. By Brendle--Schoen \cite[Lemma~20 and Proposition~21]{BrendleSchoenPreservation}, weak $\mathrm{PIC}_2$ is equivalent to weak PIC on the product with $\RR^2$. Together with \eqref{eq:operator-pic}, the normal form for bivectors in this lemma also shows that weak $\mathrm{PIC}_2$ is equivalent to nonnegative complex sectional curvature.

A metric with PIC is said to be uniformly PIC if there exists a constant $\delta>0$ such that
\begin{equation}\label{eq:uniform-pic}
	Z_{1,1}(R)\geq\delta\,\scal(R),
\end{equation}
at every point of the manifold. For $n\geq5$, Brendle--Naff \cite[Remark~2.2]{BrendleNaff} show that any weakly PIC algebraic curvature operator $R$ satisfies
\begin{equation}\label{eq:weak-pic-curvature-bound}
	|R|\leq C(n)\scal(R).
\end{equation}
On the other hand, by \eqref{eq:curvature-contractions} and the Cauchy--Schwarz inequality, every algebraic curvature operator $R$ satisfies
\begin{equation}\label{eq:scalar-contraction-bound}
	|\scal(R)|=2|\ang{R}{I}|\leq 2|R|\,|I|=\sqrt{2n(n-1)}\,|R|.
\end{equation}
For $n\geq5$, it follows from \eqref{eq:weak-pic-curvature-bound} and \eqref{eq:scalar-contraction-bound} that \eqref{eq:uniform-pic} is equivalent to the definition of uniform PIC in terms of the curvature norm given by Brendle--Naff \cite[Definition~2.1]{BrendleNaff}.

 Following the author's convention in \cite{Xu}, we define the wedge product of symmetric two-tensors $A,B$ as in B\"ohm--Wilking \cite{BoehmWilking}. Identifying them with self-adjoint endomorphisms via the metric, we set
\[
(A\wedge B)(u\wedge v)
=\frac{1}{2}\bigl(A(u)\wedge B(v)+B(u)\wedge A(v)\bigr).
\]
With the convention in \eqref{eq:curvature-operator-components}, the components of the wedge product are
\begin{equation}\label{eq:wedge-components}
	(A\wedge B)_{ijkl}
	=\frac{1}{2}(A_{ik}B_{jl}-A_{il}B_{jk}-A_{jk}B_{il}+A_{jl}B_{ik}).
\end{equation}
In an orthonormal frame the metric corresponds to the identity endomorphism $\Id$. Thus $I=g\wedge g$ corresponds to $\Id\wedge\Id$, the identity on $\Lambda^2$. Computing its contractions and isotropic curvature using \eqref{eq:curvature-contractions} and \eqref{eq:intro-pic}, respectively, we find
\begin{equation}\label{eq:constant-curvature-contractions}
	\Ric(I)=(n-1)g,\qquad \scal(I)=n(n-1),\qquad Z_{1,1}(I;F)=4.
\end{equation}
For any symmetric two-tensor $A$, we deduce from \eqref{eq:wedge-components} and \eqref{eq:curvature-contractions} that
\begin{equation}\label{eq:wedge-contractions}
	\Ric(A\wedge g)=\frac{1}{2}\bigl((n-2)A+(\tr_g A)g\bigr).
\end{equation}
Taking the trace once more, we obtain
\begin{equation}\label{eq:wedge-scalar}
	\scal(A\wedge g)=(n-1)\tr_g A.
\end{equation}
On the other hand, substituting \eqref{eq:wedge-components} into \eqref{eq:intro-pic}, we find
\begin{equation}\label{eq:wedge-isotropic}
	Z_{1,1}(A\wedge g;F)=A_{11}+A_{22}+A_{33}+A_{44}.
\end{equation}

Under the Ricci flow $\partial_tg=-2\Ric$, the curvature operator in an evolving orthonormal frame satisfies Hamilton's evolution equation \cite{HamiltonMaximum}
\begin{equation}\label{eq:curvature-evolution}
	D_tR=\Delta R+2Q(R).
\end{equation}
Here $D_t$ denotes the covariant time derivative and $Q(R)=R^2+R^\#$, where 
\begin{equation}\label{eq:curvature-square-components}
	(R^2)_{ijkl}=\frac{1}{2}\sum_{p,q=1}^n R_{ijpq}R_{klpq},
\end{equation}
and
\begin{equation}\label{eq:curvature-sharp-components}
	(R^\#)_{ijkl}=\sum_{p,q=1}^n
	\bigl(R_{ipkq}R_{jplq}-R_{iplq}R_{jpkq}\bigr).
\end{equation}
The corresponding Hamilton ODE is 
\begin{equation}\label{eq:hamilton-curvature-ode}
	\frac{\dd R}{\dd t}=Q(R).
\end{equation}

The tangent cone of a closed convex cone $C\subset S_B^2(\mathfrak{so}(n))$ at $T\in C$ is denoted by
\begin{equation}\label{eq:tangent-cone}
	T_TC=\overline{\{r(U-T): r\geq0,\ U\in C\}}.
\end{equation}
For $T\in\partial C$, a nonzero tensor $\nu\in S_B^2(\mathfrak{so}(n))$ is an \emph{inward normal} to $C$ at $T$ if
\begin{equation}\label{eq:inward-normal}
	\ang{\nu}{D}\geq0\qquad\text{for every }D\in T_TC.
\end{equation}
By \eqref{eq:tangent-cone}, we have $\pm T\in T_TC$ and $C\subset T_TC$, so \eqref{eq:inward-normal} implies
\begin{equation}\label{eq:inward-normal-support}
	\ang{\nu}{T}=0,\qquad \ang{\nu}{U}\geq0\quad\text{for every }U\in C.
\end{equation}
Conversely, by \eqref{eq:inward-normal-support} we have $\ang{\nu}{r(U-T)}=r\ang{\nu}{U}\geq0$ for $r\geq0$ and $U\in C$. Taking the closure proves \eqref{eq:inward-normal}. Since $C$ is convex, there exists an inward normal to $C$ at each boundary point.

Hamilton's tangent cone criterion \cite[Lemma~4.1]{HamiltonMaximum} states that \eqref{eq:hamilton-curvature-ode} preserves $C$ if and only if $Q(T)\in T_TC$ for every $T\in\partial C$.
Hamilton's tensor maximum principle \cite[Theorem~4.3]{HamiltonMaximum} has the following consequence. Suppose that a closed convex $O(n)$-invariant cone $C\subset S_B^2(\mathfrak{so}(n))$ is invariant under \eqref{eq:hamilton-curvature-ode}. If the curvature of a Ricci flow on a compact manifold without boundary lies in $C$ everywhere initially, it remains there throughout the interval of existence.
Thus, to prove that Ricci flow on compact manifolds preserves weak PIC, it suffices to verify that for every $T\in C_{\mathrm{PIC}}\cap S_B^2(\mathfrak{so}(n))$ and every orthonormal four-frame $F$,
\begin{equation}\label{eq:pic-boundary-reaction}
	Z_{1,1}(T;F)=0\quad\Longrightarrow\quad Z_{1,1}(Q(T);F)\geq0.
\end{equation}
Indeed, if \eqref{eq:pic-boundary-reaction} holds for all four-frames realizing equality, then for every $\varepsilon>0$ we have $Z_{1,1}(Q(T)+\varepsilon I;F)\geq4\varepsilon$ on these frames. By continuity, this expression is positive in a neighborhood of the equality frames. On the compact complement, $Z_{1,1}(T;F)$ has a positive lower bound. Thus $T+t(Q(T)+\varepsilon I)$ is weakly PIC for all sufficiently small $t>0$. Letting $\varepsilon\downarrow0$ in \eqref{eq:tangent-cone}, we see that $Q(T)$ belongs to the tangent cone of the weak PIC cone at $T$. Brendle--Schoen \cite[Corollary~10]{BrendleSchoenPreservation} proved \eqref{eq:pic-boundary-reaction}. Ricci flow on compact manifolds also preserves PIC \cite{BrendleSchoenPreservation,Nguyen}.

To construct families of curvature cones invariant under the Hamilton ODE \eqref{eq:hamilton-curvature-ode}, B\"ohm--Wilking \cite{BoehmWilking} introduced a two-parameter family of $O(n)$-equivariant linear maps $\ell_{a,b}$.
These maps played a key role in their construction of a pinching family for two-positive curvature operators.
Brendle--Tsiamis \cite{BT} also used these maps to construct the pinching cones considered here.
In our wedge product convention,
\begin{equation}\label{eq:first-branch-map}
	\ell_{a,b}(R)=R+2b\,\Ric(R)\wedge g
	+\frac{2(a-b)}{n}\scal(R)I .
\end{equation}
The orthogonal decomposition of the curvature operator shows that $\ell_{a,b}$ acts on the Weyl, traceless Ricci, and constant curvature components by the respective multipliers
\begin{equation}\label{eq:ell-multipliers}
	1,\qquad 1+(n-2)b,\qquad 1+2(n-1)a.
\end{equation}
The last two multipliers follow by contracting \eqref{eq:first-branch-map} using \eqref{eq:wedge-contractions} and \eqref{eq:wedge-scalar}. Whenever both are nonzero, $\ell_{a,b}$ is invertible. In particular, this holds for the parameters in \eqref{eq:first-branch-parameters}.

We write $\tr_F$ for the trace on the four-plane spanned by the frame $F$. Substituting \eqref{eq:first-branch-map} into the expression for isotropic curvature and using \eqref{eq:wedge-isotropic} and \eqref{eq:constant-curvature-contractions}, we obtain
\begin{equation}\label{eq:ell-frame-isotropic}
	Z_{1,1}(\ell_{a,b}(R);F)=Z_{1,1}(R;F)+2b\,\tr_F\Ric(R)
	+\frac{8(a-b)}{n}\scal(R).
\end{equation}

\subsection{Ricci curvature on $k$-planes and two-positivity}\label{subsec:ric2}

Given $1\leq k\leq n$ and a $k$-dimensional subspace $E\subset\RR^n$, choose an orthonormal basis $\{e_1,\ldots,e_k\}$ of $E$. The trace of $\Ric(R)$ on $E$
\[
	\tr_E\Ric(R)=\sum_{i=1}^k\Ric(R)(e_i,e_i)
\]
is independent of the choice of basis. Define
\begin{equation}\label{eq:ricci-k}
	\Ric_k(R)=\min_{\substack{E\subset\RR^n\\\dim E=k}}\tr_E\Ric(R),
\end{equation}
which equals the sum of the $k$ smallest eigenvalues of the Ricci tensor. For the curvature of a manifold, we use the same definition in each tangent space.

For $k\geq2$, sum the traces of the Ricci tensor on the two-planes spanned by pairs of these basis vectors. Each diagonal entry occurs exactly $k-1$ times, so
\begin{equation}\label{eq:ricci-plane-sum}
	(k-1)\tr_E\Ric(R)
	=\sum_{1\leq i<j\leq k}\tr_{\operatorname{span}\{e_i,e_j\}}\Ric(R)
	\geq\binom{k}{2}\Ric_2(R).
\end{equation}
Dividing by $k-1$ and minimizing over $E$, we obtain
\begin{equation}\label{eq:ricci-k-from-two}
	\Ric_k(R)\geq\frac{k}{2}\Ric_2(R),\qquad 2\leq k\leq n.
\end{equation}

For $n\geq4$, weak PIC and PIC imply nonnegative and positive scalar curvature, respectively \cite[Proposition~2.5]{MicallefWang}. Both allow negative Ricci eigenvalues. Brendle--Tsiamis established the following trace estimate on higher-dimensional planes.

\begin{lemma}[Brendle--Tsiamis {\cite[Lemma~2.1]{BT}}]\label{lem:weak-pic-ricci-k}
	Let $n\geq5$ and $R\in S_B^2(\mathfrak{so}(n))$. For each integer $k$ with $3\leq k\leq n$, the following hold.
	\begin{enumerate}
		\renewcommand{\theenumi}{\roman{enumi}}
		\renewcommand{\labelenumi}{\textup{(\theenumi)}}
		\item\label{item:ricci-k-weak} If $R$ is weakly PIC, then $\Ric_k(R)\geq0$.
		\item\label{item:ricci-k-strict} If $R$ has PIC, then $\Ric_k(R)>0$.
	\end{enumerate}
\end{lemma}

Part~(\ref{item:ricci-k-weak}) is Lemma~2.1 of Brendle--Tsiamis. For part~(\ref{item:ricci-k-strict}), take $t=Z_{1,1}(R)/4>0$. By \eqref{eq:constant-curvature-contractions}, $R-tI$ is weakly PIC and $\Ric_k(R)=\Ric_k(R-tI)+k(n-1)t$. The result follows from part~(\ref{item:ricci-k-weak}).

PIC alone does not imply two-positivity of the Ricci tensor. For example, let the symmetric two-tensor $A$ have two eigenvalues equal to $-1$ and $n-2$ eigenvalues equal to $1+1/(n-2)$. By \eqref{eq:wedge-isotropic} and \eqref{eq:wedge-contractions}, $Z_{1,1}(A\wedge g)=2/(n-2)>0$, whereas $\Ric_2(A\wedge g)=-1$.

For complete shrinking solitons, Li--Ni obtained a stronger result on two-positivity of the Ricci tensor.

\begin{lemma}[Li--Ni {\cite[Proposition~4.1]{LiNi}}]\label{lem:ric2}
	Let $(M^n,g,f)$ be a complete gradient shrinking Ricci soliton with $n\geq5$. Then the following hold.
	\begin{enumerate}
		\renewcommand{\theenumi}{\roman{enumi}}
		\renewcommand{\labelenumi}{\textup{(\theenumi)}}
		\item\label{item:ric2-weak} If the soliton is weakly PIC, its Ricci tensor is two-nonnegative, i.e., $\Ric_2\geq0$.
		\item\label{item:ric2-strict} If the soliton has PIC, its Ricci tensor is two-positive, i.e., $\Ric_2>0$.
	\end{enumerate}
\end{lemma}

	Part~(\ref{item:ric2-weak}) is Proposition~4.1 of Li--Ni. For part~(\ref{item:ric2-strict}), part~(\ref{item:ric2-weak}) gives $\Ric_2\geq0$. Suppose that $\Ric_2(p)=0$ at some point $p$. At $p$ choose orthonormal eigenvectors $e_1,e_2$ corresponding to the two smallest eigenvalues of the Ricci tensor. Then $\Ric(e_1,e_1)+\Ric(e_2,e_2)=0$. By the self-similar flow formula \eqref{eq:soliton-self-similar-flow}, the soliton generates a complete ancient Ricci flow on $(-\infty,1)$ with $g(0)=g$. Each time slice is a positive multiple of a pullback of $g$ and hence is nonflat and has PIC. As Li--Ni observe after Proposition~5.2, the pair $(e_1,e_2)$ at time zero therefore extends to an orthonormal four-frame with zero isotropic curvature, contradicting PIC.

\subsection{The initial cone and the family of pinching cones}\label{subsec:cone-family}

Consider the closed convex cone $C_{\mathrm{Ric}_2}=\{R\in S_B^2(\mathfrak{so}(n)):\Ric_2(R)\geq0\}$ and define the initial cone by
\begin{equation}\label{eq:C-zero}
	C_0=C_{\mathrm{PIC}}\cap C_{\mathrm{Ric}_2}.
\end{equation}
We take the interiors, boundaries, and tangent cones of $C_0$ and of the cones $C(b)$ defined below in $S_B^2(\mathfrak{so}(n))$. By Lemma~\ref{lem:ric2}(\ref{item:ric2-strict}), on a complete shrinking soliton with PIC in dimension at least five, the Ricci tensor has positive trace on every two-plane. Combining this with \eqref{eq:C-zero}, we obtain the following proposition.
\begin{proposition}\label{prop:pointwise-interior}
	For $n\geq5$, the curvature at every point of a complete shrinking soliton with PIC lies in $\operatorname{int}C_0$.
\end{proposition}

By compactness of the spaces of orthonormal two- and four-frames, PIC and two-positivity of the Ricci tensor are open conditions. Conversely, subtracting a sufficiently small positive multiple of $I$ from an interior point of $C_0$ preserves both weak inequalities, so the original inequalities are strict.
To improve pointwise PIC to uniform PIC, we use the first of the two families of pinching cones constructed by Brendle--Tsiamis \cite[Section~1.1]{BT} to establish a pinching estimate toward weak $\mathrm{PIC}_1$.

\begin{definition}[The Brendle--Tsiamis family of pinching cones {\cite[Definition~3.1]{BT}}]\label{def:first-branch-cone}
	Let $n\geq5$ and choose the parameters
	\begin{equation}\label{eq:first-branch-parameters}	
		0<b\leq b(n)=\frac{1}{4(n-2)},\quad a(b)=b+\frac{n-1}{2}b^2.
	\end{equation} For $0<b\leq b(n)$,
	let $\mathcal E(b)$ denote the set of algebraic curvature operators $S\in S_B^2(\mathfrak{so}(n))$ satisfying the following two constraints.
	\begin{enumerate}
		\renewcommand{\theenumi}{\roman{enumi}}
		\renewcommand{\labelenumi}{\textup{(\theenumi)}}
		\item The trace of the Ricci tensor on two-planes satisfies
		\begin{equation}\label{eq:first-branch-ricci}
			\Ric_2(S)\geq-\frac{4b}{5n}\scal(S).
		\end{equation}
		\item $S$ admits a decomposition $U+N$ with $N\in S^2(\mathfrak{so}(n))$, $N\geq 0$, and $U\in C_{\mathrm{PIC}}$ such that for every orthonormal frame $\{e_1,\ldots,e_n\}$,
		\begin{equation}\label{eq:first-branch-ricci-difference}
			\Ric(S)_{22}-\Ric(S)_{11}
			\leq\left(\frac{\scal(S)}{(n-2)b}
				\sum_{p=3}^n(N_{1p1p}+N_{2p2p})\right)^{1/2}.
		\end{equation}
		Here $U$ and $N$ may be general self-adjoint operators and need not satisfy the first Bianchi identity.
	\end{enumerate}
With the parameters fixed, the Brendle--Tsiamis pinching cone is defined via the B\"ohm--Wilking linear map \eqref{eq:first-branch-map} by
	\begin{equation}\label{eq:first-branch-cone}
		C(b)=\ell_{a(b),b}\bigl(\mathcal E(b)\bigr).
	\end{equation}
\end{definition}

By \eqref{eq:operator-pic}, $N\geq0$ implies $Z_{1,1}(N;F)\geq0$. Thus the decomposition above ensures that $S$ is weakly PIC. By \eqref{eq:weak-pic-curvature-bound}, if $S\neq0$, then $\scal(S)>0$.

A key feature of the Brendle--Tsiamis family of pinching cones is transversal invariance.

\begin{proposition}[{\cite[Proposition~3.9]{BT}}]\label{prop:cone-transverse}
	Let $n\geq5$. For every $0<b\leq b(n)$, $C(b)$ is a closed convex $O(n)$-invariant cone that is transversally invariant under the Hamilton ODE \eqref{eq:hamilton-curvature-ode}. More precisely, if $T\in\partial C(b)\setminus\{0\}$, then $Q(T)\in\operatorname{int}(T_TC(b))$.
\end{proposition}

We now deduce from Definition~3.1 of Brendle--Tsiamis \cite{BT} that every compact subset of $\operatorname{int}C_0$ lies in $\operatorname{int}C(b)$ for all sufficiently small $b>0$. We use this inclusion to select the contact points in \eqref{eq:contact-parameter-choice}--\eqref{eq:contact-local-entry} and to identify the limiting inward normal in \eqref{eq:contact-eventual-entry}.

\begin{proposition}\label{prop:cone-compact-entry}
	Let $n\geq5$ and let $K\subset\operatorname{int}C_0$ be compact. There exists $b_*\in(0,b(n)]$ such that $K\subset\operatorname{int}C(b)$ for every $0<b<b_*$.
\end{proposition}

\begin{proof}
	Choose a compact neighborhood $K'$ of $K$ in $\operatorname{int}C_0$. Given $T\in K'$, to prove $T\in C(b)$ it suffices by \eqref{eq:first-branch-cone} to check that the preimage $S=\ell_{a(b),b}^{-1}(T)$ satisfies the two constraints in Definition~3.1 of Brendle--Tsiamis, namely \eqref{eq:first-branch-ricci} and \eqref{eq:first-branch-ricci-difference}.

	Since $K'\subset\operatorname{int}C_0$, $T$ is an interior point of $C_0$ and remains in $C_0$ after a sufficiently small translation in the direction $-I$. By \eqref{eq:C-zero} and \eqref{eq:constant-curvature-contractions}, we have $Z_{1,1}(T)>0$ and $\Ric_2(T)>0$. Taking $k=n$ in \eqref{eq:ricci-k-from-two}, we find $\scal(T)\geq n\Ric_2(T)/2>0$. By compactness, we can choose $\eta,m>0$ and $M\geq0$ such that for every $T\in K'$,
	\[
		Z_{1,1}(T)\geq8\eta,\qquad
		\Ric_2(T)\geq2\eta,\qquad
		\scal(T)\geq2m,\qquad
		|\Ric(T)|\leq M.
	\]

	By \eqref{eq:first-branch-parameters} and \eqref{eq:ell-multipliers}, as $b\downarrow0$ all three multipliers of $\ell_{a(b),b}$ tend to $1$. Hence the inverse map tends to the identity and $S=\ell_{a(b),b}^{-1}(T)\to T$ uniformly on $K'$. By \eqref{eq:minimal-isotropic-curvature} and \eqref{eq:ricci-k}, the minimum isotropic curvature and the minimum trace of the Ricci tensor over two-planes are continuous. The scalar curvature and the Ricci contraction are continuous as well. We may therefore choose a single $b_1\in(0,b(n)]$ such that for $0<b<b_1$, the first three quantities at $S$ are bounded below by $4\eta$, $\eta$, and $m$, respectively, and $|\Ric(S)|\leq M+1$. In any orthonormal frame the absolute value of each diagonal Ricci entry is bounded by $|\Ric(S)|$. Taking $L=2(M+1)$, we conclude that
	\begin{equation}\label{eq:compact-entry-margin}
		Z_{1,1}(S)\geq4\eta,\qquad
		\Ric_2(S)\geq\eta,\qquad
		\scal(S)\geq m,\qquad
		\Ric(S)_{22}-\Ric(S)_{11}\leq L.
	\end{equation}
	The second and third bounds in \eqref{eq:compact-entry-margin} ensure that the first constraint \eqref{eq:first-branch-ricci} holds.

	For the second constraint, take $N=\eta I$ and set $U=S-N$. By \eqref{eq:constant-curvature-contractions} and \eqref{eq:compact-entry-margin}, $N$ is positive semidefinite and $Z_{1,1}(U)=Z_{1,1}(S)-4\eta\geq0$. The right-hand side of \eqref{eq:first-branch-ricci-difference} now satisfies
	\begin{equation}\label{eq:compact-entry-difference-bound}
		\sqrt{\frac{2\eta\,\scal(S)}{b}}\geq \sqrt{\frac{2\eta m}{b}} .
	\end{equation}
	Set
	\begin{equation}\label{eq:compact-entry-threshold}
		b_2=\frac{2\eta m}{(L+1)^2},
		\qquad b_*=\min\{b_1,b_2\}.
	\end{equation}
	For every $0<b<b_*$, the expression in \eqref{eq:compact-entry-difference-bound} is greater than $L$, so the second constraint also holds. Thus $K'\subset C(b)$. Since $K\subset\operatorname{int}K'$, we conclude that $K\subset\operatorname{int}C(b)$.
\end{proof}

On the other hand, each pinching cone with a fixed positive parameter provides a uniform PIC bound. For convenience, we record this direct consequence of the cone construction and trace estimate of Brendle--Tsiamis (see Lemma~\ref{lem:weak-pic-ricci-k} and Definition~\ref{def:first-branch-cone}).

\begin{proposition}[A uniform PIC bound for the Brendle--Tsiamis pinching cones]\label{prop:cone-pic-gap}
	Let $n\geq5$. Given $0<b\leq b(n)$, for every $R\in C(b)$ we have
	\begin{equation}\label{eq:first-branch-pic-gap}
		Z_{1,1}(R)\geq\frac{4(n-1)b^2}{n(1+(n-1)b)^2}\,\scal(R).
	\end{equation}
\end{proposition}
\begin{proof}
	By \eqref{eq:first-branch-cone}, write $R=\ell_{a(b),b}(S)$ with $S\in\mathcal E(b)$. Minimizing over four-frames in \eqref{eq:ell-frame-isotropic} and estimating the trace of the Ricci tensor on four-planes by \eqref{eq:ricci-k}, we obtain
	\begin{equation}
		Z_{1,1}(R)\geq Z_{1,1}(S)+2b\,\Ric_4(S)+\frac{8(a(b)-b)}{n}\scal(S).
	\end{equation}
	The decomposition in Definition~\ref{def:first-branch-cone} and \eqref{eq:operator-pic} imply that $S$ is weakly PIC, so the first term is nonnegative. By Lemma~\ref{lem:weak-pic-ricci-k}, $\Ric_4(S)\geq0$, so the second term is also nonnegative. Dropping both terms, we arrive at
	\[
		Z_{1,1}(R)\geq \frac{8(a(b)-b)}{n}\scal(S)
		=\frac{4(n-1)b^2}{n(1+(n-1)b)^2}\scal(R).
	\]
	The last equality uses the value of $a(b)$ in \eqref{eq:first-branch-parameters} and the scalar curvature multiplier in \eqref{eq:ell-multipliers} \cite[equation~(21)]{BT}.
\end{proof}

\subsection{Basic identities and estimates for gradient Ricci solitons}\label{subsec:soliton-identities}

Let $(M^n,g,f)$ be a connected gradient Ricci soliton satisfying \eqref{eq:gradient-soliton}. By the general form of Hamilton's identity  \cite{HamiltonFormation}, there is a constant $C$ such that
\begin{equation}\label{eq:soliton-constant}
	\scal+|\nabla f|^2-2\lambda f=C.
\end{equation}

On functions and tensor fields, we write the drift Laplacian as
\begin{equation}\label{eq:drift-laplacian}
	\Delta_f=\tr_g\nabla^2-\nabla_{\nabla f}.
\end{equation}
In what follows, we assume that $g$ is complete. By Zhang \cite[Theorem~1.3(i)]{ZhangCompleteness}, $\nabla_g f$ is a complete vector field. Let $\Phi_t$ be the family of diffeomorphisms generated by the time-dependent vector field $(1-2\lambda t)^{-1}\nabla_g f$, with $\Phi_0=\mathrm{id}$. Then the associated self-similar Ricci flow is
\begin{equation}\label{eq:soliton-self-similar-flow}
	g(t)=(1-2\lambda t)\Phi_t^*g,\qquad 1-2\lambda t>0.
\end{equation}

Choose an orthonormal frame $\{e_i\}$ at $p\in M$ and parallel translate it along $\Phi_t(p)$ to obtain $\{E_i(t)\}$. By \eqref{eq:gradient-soliton}, the frame
\[
	e_i(t)=(1-2\lambda t)^{-1/2}(\mathrm d\Phi_t)^{-1}E_i(t)
\]
satisfies $\partial_t e_i=\lambda e_i-\nabla_{e_i}\nabla f=\Ric^\sharp(e_i)$ at $t=0$. By \eqref{eq:soliton-self-similar-flow}, the matrix of $R_{g(t)}(p)$ in this frame is $(1-2\lambda t)^{-1}R_g(\Phi_t(p))$, where the matrix on the right is taken in the parallel frame. Thus
\[
	D_tR\big|_{t=0}=2\lambda R+\nabla_{\nabla f}R.
\]
Substituting into \eqref{eq:curvature-evolution} and using \eqref{eq:drift-laplacian}, we obtain
\begin{equation}\label{eq:soliton-curvature-drift}
	\Delta_f R=2\lambda R-2Q(R).
\end{equation}
Taking the divergence of \eqref{eq:gradient-soliton} and using the contracted Bianchi identity, we find $\mathrm d\scal=2\Ric(\nabla f,\cdot)$. Taking the divergence once more and substituting $\nabla^2f=\lambda g-\Ric$, we conclude that
\begin{equation}\label{eq:soliton-scalar-drift}
	\Delta_f\scal=2\lambda\scal-2|\Ric|^2.
\end{equation}

We now consider shrinking solitons. With $\lambda=\frac{1}{2}$, \eqref{eq:soliton-constant} allows us to add a suitable constant to $f$ so that
\begin{equation}\label{eq:shrinker-normalization}
	f=\scal+|\nabla f|^2.
\end{equation}
Tracing \eqref{eq:gradient-soliton}, we have $\Delta f=\frac{n}{2}-\scal$. Combining this with \eqref{eq:shrinker-normalization}, we find
\begin{equation}\label{eq:shrinker-potential-drift}
	\Delta_f f=\frac{n}{2}-f.
\end{equation}
By \eqref{eq:soliton-self-similar-flow}, a shrinking soliton generates a complete ancient solution to the Ricci flow. Hence $\scal\geq0$ by Corollary~2.5 of B.-L. Chen \cite{BChen}. Together with \eqref{eq:shrinker-normalization}, this implies
\begin{equation}\label{eq:shrinker-potential-bounds}
	0\leq\scal\leq f,\qquad |\nabla f|^2\leq f.
\end{equation}
In particular, \eqref{eq:shrinker-potential-bounds} shows that $\sqrt f$ is $\frac{1}{2}$-Lipschitz, that is,
\begin{equation}\label{eq:shrinker-root-lipschitz}
	\bigl|\sqrt{f(x)}-\sqrt{f(y)}\bigr|\leq\frac{1}{2} d_g(x,y)
	\qquad (x,y\in M).
\end{equation}

In the noncompact case, Cao--Zhou also established a quadratic lower growth bound for the potential.

\begin{lemma}[Cao--Zhou {\cite[Theorem~1.1]{CZ}}]\label{lem:shrinker-growth}
	Let $(M^n,g,f)$ be a complete noncompact gradient shrinking Ricci soliton with $\lambda=\frac{1}{2}$, and suppose that $f$ satisfies \eqref{eq:shrinker-normalization}. Fix $p\in M$ and write $r(x)=d_g(p,x)$. Then there exist constants $c_1,c_2>0$ such that
	\begin{equation}\label{eq:shrinker-growth}
		\frac{1}{4}\bigl(r(x)-c_1\bigr)_+^2\leq f(x)\leq\frac{1}{4}\bigl(r(x)+c_2\bigr)^2
		\qquad (x\in M),
	\end{equation}
	where $s_+=\max\{s,0\}$.
\end{lemma}

By \eqref{eq:shrinker-growth}, $f(x)\to\infty$ as $x\to\infty$. Thus each sublevel set $\{f\leq A\}$ is compact.

\section{Construction of a steady soliton limit}\label{sec:contacts}

For a noncompact shrinking soliton with PIC, the global pinching condition requires that a single pinching cone with positive parameter contain the curvature operators at all points of the manifold. Its failure means that
\begin{equation}\label{eq:global-entry-failure}
		\forall b\in(0,b(n)]\quad \exists x\in M
		\quad R(x)\notin C(b).
	\end{equation}
If $R(x)\in C(b)$ for all $x\in M$ and some fixed $b\in(0,b(n)]$, then \eqref{eq:first-branch-pic-gap} implies uniform PIC. Thus a shrinking soliton with PIC that is not uniformly PIC must satisfy \eqref{eq:global-entry-failure}.

In this section, assuming \eqref{eq:global-entry-failure}, we construct a sequence of points escaping to infinity along which the scalar curvature tends to infinity. After rescaling by the scalar curvature at these points and passing to a subsequence, we obtain a noncollapsed gradient steady Ricci soliton. At the basepoint of the limit there is an orthonormal four-frame with zero isotropic curvature whose span carries the entire trace of the Ricci tensor. We will use this equality to prove the isometric splitting in the next section.

\begin{proposition}\label{prop:final-limit}
	Let $(M^n,g,f)$ be a connected complete noncompact shrinking soliton with PIC, where $n\geq5$. If the global pinching condition fails as in \eqref{eq:global-entry-failure}, then the following hold.
	\begin{enumerate}
		\renewcommand{\theenumi}{\roman{enumi}}
		\renewcommand{\labelenumi}{\textup{(\theenumi)}}
		\item\label{item:final-geometry} There exists a connected complete gradient steady Ricci soliton $(Y^n,g_Y,u,p)$ with bounded curvature, weak PIC, and $\Ric_2\geq0$. Moreover, it is noncollapsed at all curvature scales.
		\item\label{item:final-frame} At $p$ there is an orthonormal four-frame $F$ with span $V$ such that
		\begin{equation}\label{eq:equality-frame}
			\scal (p)=1,\qquad Z_{1,1}(R(p);F)=0,\qquad \tr_V\Ric(p)=1.
		\end{equation}
		If $n=5$, then $Y$ has nonnegative sectional curvature.
	\end{enumerate}
\end{proposition}

To prove Proposition~\ref{prop:final-limit}, we first use an exponential barrier to select contact points and determine the blow-up scale. We then construct a steady soliton limit and finally let the barrier exponent tend to $1$ to obtain the desired equality.

\subsection{Contact points and the blow-up scale}\label{subsec:contact}

For $b\in(0,b(n)]$ and $T\in S_B^2(\mathfrak{so}(n))$, define the distance from $T$ to $C(b)$ in the direction of $I$ by
\begin{equation}\label{eq:directional-distance}
	d_{C(b)}(T):=\min\{t\geq0:T+tI\in C(b)\}.
\end{equation}
By \eqref{eq:uniform-barrier-ball} below, $I\in\operatorname{int}C(b)$, so $T+tI\in C(b)$ for all sufficiently large $t$. Since $C(b)$ is a closed convex cone containing $I$, the set in \eqref{eq:directional-distance} is a closed interval of the form $[d_{C(b)}(T),\infty)$. If $d_{C(b)}(T)>0$, then $T+d_{C(b)}(T)I\in\partial C(b)$. For $t>d_{C(b)}(T)$, the convex cone property implies $T+tI\in\operatorname{int}C(b)$.

Take a closed ball centered at $I$ and contained in $\operatorname{int}C_0$. By Proposition~\ref{prop:cone-compact-entry}, this ball lies in $\operatorname{int}C(b)$ for all sufficiently small $b>0$. In fact, after reducing its radius, we can ensure this inclusion throughout the parameter range $0<b\leq b(n)$. By \eqref{eq:first-branch-parameters} and \eqref{eq:ell-multipliers},
\[
	\ell_{a(b),b}^{-1}(I)=\frac{I}{(1+(n-1)b)^2},
	\qquad 0<b\leq b(n).
\]
These preimages are positive multiples of $I$ with multipliers uniformly bounded away from zero. Since all the multipliers in \eqref{eq:ell-multipliers} are at least one, $S=\ell_{a(b),b}^{-1}(R)$ satisfies
\[
	\left|S-\frac{I}{(1+(n-1)b)^2}\right|
	=\left|\ell_{a(b),b}^{-1}(R-I)\right|\leq |R-I|.
\]
Thus for $R$ sufficiently close to $I$, uniformly in $b$, $S$ is positive definite and $\Ric_2(S)>0$, so \eqref{eq:first-branch-ricci} holds.

For \eqref{eq:first-branch-ricci-difference} take $U=N=S/2$. Both operators are positive definite, so $U$ is weakly PIC. Since $\scal(S)$ and all the sums $N_{1p1p}+N_{2p2p}$ have uniform positive lower bounds and $b\leq b(n)$, the right-hand side of the inequality also has a uniform positive lower bound. The left-hand side $\Ric(S)_{22}-\Ric(S)_{11}$ vanishes at every positive multiple of $I$. By shrinking the neighborhood of $I$, we can make the left-hand side smaller than this bound uniformly in $b$ and in the frame. Thus the open neighborhood lies in every $C(b)$. Reducing the radius of the original closed ball so that it lies in this neighborhood, we obtain $r_0>0$ such that
\begin{equation}\label{eq:uniform-barrier-ball}
	\overline B(I,r_0)\subset\operatorname{int}C_0
	\quad\text{and}\quad
	\overline B(I,r_0)\subset\operatorname{int}C(b)
	\quad\text{for every }0<b\leq b(n).
\end{equation}
In particular, for $T\neq0$, \eqref{eq:uniform-barrier-ball} implies $I+r_0T/|T|\in C(b)$, and hence $T+(|T|/r_0)I\in C(b)$. Thus for every $T$, including $T=0$,
\begin{equation}\label{eq:distance-decay-estimate}
d_{C(b)}(T)\leq  \frac{|T|}{r_0}.
\end{equation}
We use this common radius in the distance estimate \eqref{eq:distance-decay} and the bound \eqref{eq:contact-normalized-normal} for the inward normals.

For fixed $b\in(0,b(n)]$ and $\alpha>0$, we seek the smallest $\varepsilon\geq0$ such that $R+\varepsilon e^{\alpha f}I\in C(b)$ throughout $M$. Following the barrier argument of Naff \cite{Naff}, we weight the directional distance $d_{C(b)}(R)$ by $e^{-\alpha f}$. Since $d_{C(b)}(R)$ grows at most linearly in $f$, the weighted distance tends to zero at infinity. If the curvature does not lie in the cone everywhere, the weighted distance is positive somewhere and therefore attains a positive maximum. This maximum determines the coefficient of the barrier, and any maximizer is a point where the translated curvature meets the boundary of the cone.

To ensure that the contact points escape to infinity, we choose $b_j$ so that the weighted distance vanishes on $\{f\leq j\}$ but is strictly positive somewhere.

\begin{lemma}\label{lem:barrier-contacts}
	Let $(M^n,g,f)$ be a connected complete noncompact shrinking soliton with PIC, where $n\geq5$, and assume \eqref{eq:global-entry-failure}. Suppose the potential $f$ satisfies \eqref{eq:shrinker-normalization}.
	Given a barrier exponent $\alpha>0$, we can choose a sequence $b_j\in(0,b(n))$ with $b_j\downarrow0$ such that the following hold.
	\begin{enumerate}
		\renewcommand{\theenumi}{\roman{enumi}}
		\renewcommand{\labelenumi}{\textup{(\theenumi)}}
		\item\label{item:barrier-local-entry} Whenever $f(x)\leq j$, we have $R(x)\in\operatorname{int}C(b_j)$.
		\item\label{item:barrier-maximizer} The weighted distance $e^{-\alpha f}d_{C(b_j)}(R)$ attains its positive maximum $\varepsilon_j$ at $x_j$, and $f(x_j)>j$.
		\item\label{item:barrier-boundary} Set $\tau_j=\varepsilon_j e^{\alpha f}$ and $S_j=R+\tau_j I$. Then $S_j$ lies in $C(b_j)$ everywhere, and $S_j(x_j)\in\partial C(b_j)\setminus\{0\}$.
	\end{enumerate}
\end{lemma}

\begin{proof}
	\noindent\textup{(\ref{item:barrier-local-entry})}\enspace By Lemma~\ref{lem:shrinker-growth}, each sublevel set $\{f\leq j\}$ is compact. The orthonormal frame bundle over this set is compact. Its image under the curvature operator map is therefore compact and lies in $\operatorname{int}C_0$ by Proposition~\ref{prop:pointwise-interior} and $O(n)$-invariance. By Proposition~\ref{prop:cone-compact-entry}, for each $j$ this compact set is contained in $\operatorname{int}C(b)$ for all sufficiently small $b>0$. Thus we can choose $b_j$ inductively so that
	\begin{equation}\label{eq:contact-parameter-choice}
		0<b_1<b(n),\qquad 0<b_j<b_{j-1}/2\quad(j\geq2),
	\end{equation}
	and
	\begin{equation}\label{eq:contact-local-entry}
		R(x)\in\operatorname{int}C(b_j)\qquad(f(x)\leq j).
	\end{equation}
	Condition \eqref{eq:contact-parameter-choice} ensures that $b_j\downarrow0$, while the common closed ball inclusion \eqref{eq:uniform-barrier-ball} applies directly to each $b_j$.

	\noindent\textup{(\ref{item:barrier-maximizer})}\enspace For each $j$ consider the weighted distance function
	\begin{equation}\label{eq:contact-weighted-distance}
		x\longmapsto e^{-\alpha f(x)}d_{C(b_j)}(R(x)).
	\end{equation}
	Since a convex cone is closed under addition, it follows from \eqref{eq:distance-decay-estimate} that for any $T,H\in S_B^2(\mathfrak{so}(n))$,
	\[
		d_{C(b_j)}(T+H)\leq d_{C(b_j)}(T)+d_{C(b_j)}(H)
		\leq d_{C(b_j)}(T)+\frac{|H|}{r_0}.
	\]
	Replacing $(T,H)$ by $(T+H,-H)$ gives the opposite bound. Thus the directional distance is Lipschitz, and the weighted distance is continuous. By \eqref{eq:distance-decay-estimate} again,
	\begin{equation}\label{eq:distance-decay-1}
			0\leq e^{-\alpha f(x)}d_{C(b_j)}(R(x))
\leq r_0^{-1}|R(x)|e^{-\alpha f(x)} 
	\end{equation}
	and applying \eqref{eq:weak-pic-curvature-bound} and \eqref{eq:shrinker-potential-bounds} successively in \eqref{eq:distance-decay-1}, we obtain
	\begin{equation}\label{eq:distance-decay}
		0\leq e^{-\alpha f(x)}d_{C(b_j)}(R(x))
		\leq C(n)r_0^{-1}\scal(x)e^{-\alpha f(x)}
		\leq C(n)r_0^{-1} f(x)e^{-\alpha f(x)}.
\end{equation}
	By \eqref{eq:shrinker-growth}, as $x\to\infty$ we have $f(x)\to\infty$, so the right-hand side of \eqref{eq:distance-decay} tends to zero. By \eqref{eq:global-entry-failure} we can choose $y\in M$ such that $d_{C(b_j)}(R(y))>0$. We may therefore take $A>f(y)$ so that all values of the weighted distance on $\{f>A\}$ are smaller than its value at $y$. Its maximum on the compact set $\{f\leq A\}$ is therefore a global maximum. Choose a maximizer $x_j$ and write
	\begin{equation}\label{eq:barrier-amplitude}
		\varepsilon_j=\max_{x\in M}\bigl(e^{-\alpha f(x)}d_{C(b_j)}(R(x))\bigr)
			=e^{-\alpha f(x_j)}d_{C(b_j)}(R(x_j))>0 .
	\end{equation}
	By \eqref{eq:contact-local-entry}, the weighted distance vanishes on $\{f\leq j\}$, so $f(x_j)>j$.

	\noindent\textup{(\ref{item:barrier-boundary})}\enspace With $\varepsilon_j$ as in \eqref{eq:barrier-amplitude}, define
	\begin{equation}\label{eq:barrier-contact}
		\tau_j(x)=\varepsilon_j e^{\alpha f(x)},\qquad S_j(x)=R(x)+\tau_j(x)I.
	\end{equation}
	Multiplying \eqref{eq:barrier-amplitude} by $e^{\alpha f(x)}$, we find
	\begin{equation}\label{eq:contact-shift-minimal}
		\tau_j(x)\geq d_{C(b_j)}(R(x))\quad(x\in M),\qquad
		\tau_j(x_j)=d_{C(b_j)}(R(x_j))>0 .
	\end{equation}
	By \eqref{eq:directional-distance} and the discussion following it, $S_j(x)\in C(b_j)$ for all $x\in M$, and $S_j(x_j)\in\partial C(b_j)$. Moreover, since $\scal(x_j)>0$, it follows from \eqref{eq:constant-curvature-contractions} that
	\[
	\scal(S_j(x_j))=\scal(x_j)+n(n-1)\tau_j(x_j)>0 .
	\]
	Hence $S_j(x_j)\neq0$.

\end{proof}

By Lemma~\ref{lem:barrier-contacts}, the contact points $x_j$ escape to infinity, and
\[
	R(x_j)\in\operatorname{int}C_0\setminus C(b_j),\qquad
	R(x_j)+\tau_j(x_j)I\in\partial C(b_j).
\]

We next show that for $\frac{1}{2}<\alpha<1$, we have $\scal(x_j)\to\infty$ and a subsequence of the normalized curvature operators converges to the boundary of $C_0$. To this end we pair the curvature drift equation with an inward normal at each contact point. The condition $\alpha<1$ makes the coefficient $-\alpha(1-\alpha)$ of $f$ in the drift term negative, while $\alpha>\frac{1}{2}$ will ensure positivity of the trace of the Ricci tensor on every two-plane after perturbation (see \eqref{eq:active-ricci-trace}).

\begin{lemma}\label{lem:cone-contacts}
	Under the hypotheses of Lemma~\ref{lem:barrier-contacts}, take a barrier exponent $\alpha\in(\frac{1}{2},1)$ and the sequence of contact points $x_j$ constructed in part~(\ref{item:barrier-maximizer}) of that lemma. Along a suitable subsequence the following hold.
	\begin{enumerate}
		\renewcommand{\theenumi}{\roman{enumi}}
		\renewcommand{\labelenumi}{\textup{(\theenumi)}}
		\item\label{item:contact-scale} The scalar curvature and the potential at the contact points satisfy
		\begin{equation}\label{eq:ratio-A}
			\scal(x_j)\longrightarrow\infty,\qquad \frac{f(x_j)}{\scal(x_j)}\longrightarrow\Lambda_\alpha\in[1,\infty).
		\end{equation}
		\item\label{item:contact-limit-normal} In suitable orthonormal frames we have
		\begin{equation}\label{eq:contact-limit-curvature}
			\frac{R(x_j)}{\scal(x_j)}\longrightarrow T_\alpha\in\partial C_0,
			\qquad \scal(T_\alpha)=1.
		\end{equation}
		The cone $C_0$ admits an inward normal $\nu_\alpha$ at $T_\alpha$ such that $\ang{\nu_\alpha}{I}=1$ and
		\begin{equation}\label{eq:Da}
			4\ang{\nu_\alpha}{\Ric(T_\alpha)\wedge g}\geq \alpha^2+\alpha(1-\alpha)\Lambda_\alpha\geq \alpha.
		\end{equation}
	\end{enumerate}
\end{lemma}

\begin{proof}
	\noindent\textup{(\ref{item:contact-scale})}\enspace In the notation of \eqref{eq:barrier-contact}, choose an inward normal $\nu_j$ to $C(b_j)$ at $S_j(x_j)$. By \eqref{eq:inward-normal-support} and the common closed ball inclusion \eqref{eq:uniform-barrier-ball},
	\[
		0\leq\left\langle\nu_j,I-r_0\frac{\nu_j}{|\nu_j|}\right\rangle
		=\ang{\nu_j}{I}-r_0|\nu_j|.
	\]
	Thus $\ang{\nu_j}{I}>0$, and we can normalize $\nu_j$ so that
	\begin{equation}\label{eq:contact-normalized-normal}
		\ang{\nu_j}{I}=1,\qquad
		\ang{\nu_j}{S_j(x_j)}=0,\qquad |\nu_j|\leq r_0^{-1}.
	\end{equation}
	
	In a normal neighborhood of $x_j$, extend $\nu_j$ by parallel transport along radial geodesics. By the $O(n)$-invariance of $C(b_j)$ and \eqref{eq:inward-normal-support}, we have $\ang{\nu_j}{S_j}\geq0$, with equality at $x_j$. Since the extension is parallel along each radial geodesic, for every $v\in T_{x_j}M$ we have at $x_j$
	\[
		\nabla_v\nu_j=0,\qquad \nabla^2_{v,v}\nu_j=0.
	\]
	Hence $\Delta_f\nu_j=0$ at $x_j$ by \eqref{eq:drift-laplacian}. Applying the product rule at the minimum point $x_j$, we obtain
	\begin{equation}\label{eq:support-minimum}
		0\leq \Delta_f\ang{\nu_j}{S_j}
		=\ang{\nu_j}{\Delta_f S_j}\qquad\text{at }x_j.
	\end{equation}
	
	We work at $x_j$. By \eqref{eq:barrier-contact}, $\nabla I=0$, and \eqref{eq:soliton-curvature-drift} with $\lambda=\frac{1}{2}$, we have
	\begin{equation}\label{eq:support-drift}
		\Delta_f S_j=R-2Q(R)+(\Delta_f\tau_j)I.
	\end{equation}
	Using the B\"ohm--Wilking identity $R+R\# I=\Ric(R)\wedge g$ \cite[Lemma~2.1]{BoehmWilking} and $Q(I)=(n-1)I$, we obtain
	\begin{equation}\label{eq:support-shift}
		Q(S_j)=Q(R)+2\tau_j\,\Ric(R)\wedge g+(n-1)\tau_j^2 I.
	\end{equation}
	By \eqref{eq:barrier-contact} and \eqref{eq:contact-normalized-normal}, $\ang{\nu_j}{R}=-\tau_j$ and $\ang{\nu_j}{I}=1$. Substituting \eqref{eq:support-shift} into \eqref{eq:support-drift} and taking the inner product with $\nu_j$, we find
	\begin{equation}\label{eq:support-pairing}
		\begin{aligned}
			\ang{\nu_j}{\Delta_f S_j}
			&=-2\ang{\nu_j}{Q(S_j)}+(\Delta_f-1)\tau_j\\
			&\quad+4\tau_j\ang{\nu_j}{\Ric(R)\wedge g}+2(n-1)\tau_j^2.
		\end{aligned}
	\end{equation}
	By Proposition~\ref{prop:cone-transverse} and \eqref{eq:inward-normal},
	\begin{equation}\label{eq:support-tangent}
		Q(S_j(x_j))\in T_{S_j(x_j)}C(b_j)
		\quad\Longrightarrow\quad \ang{\nu_j}{Q(S_j(x_j))}\geq0.
	\end{equation}
	Combining \eqref{eq:support-minimum}, \eqref{eq:support-pairing}, and \eqref{eq:support-tangent}, we conclude that
	\begin{equation}\label{eq:support-reaction}
		0\leq(\Delta_f-1)\tau_j+4\tau_j\ang{\nu_j}{\Ric(R)\wedge g}
		+2(n-1)\tau_j^2.
	\end{equation}
	
	Applying the chain rule to $e^{\alpha f}$ and substituting \eqref{eq:shrinker-potential-drift} and \eqref{eq:shrinker-normalization}, we compute
	\begin{equation}\label{eq:exp-drift}
		\begin{aligned}
			\frac{(\Delta_f-1)e^{\alpha f}}{e^{\alpha f}}
			&=\alpha\Delta_f f+\alpha^2|\nabla f|^2-1\\
			&=\frac{\alpha n}{2}-1-\alpha(1-\alpha)f-\alpha^2\scal .
		\end{aligned}
	\end{equation}
	Since $\tau_j=\varepsilon_j e^{\alpha f}$ with $\varepsilon_j>0$ constant, dividing \eqref{eq:support-reaction} by $\tau_j$ and using \eqref{eq:exp-drift} gives
	\begin{equation}\label{eq:key-contact}
		\begin{aligned}
			\alpha(1-\alpha)f+\alpha^2\scal
			&\leq\frac{\alpha n}{2}-1+4\ang{\nu_j}{\Ric(R)\wedge g}+2(n-1)\tau_j.
		\end{aligned}
	\end{equation}
	By \eqref{eq:barrier-contact}, \eqref{eq:contact-normalized-normal}, and \eqref{eq:weak-pic-curvature-bound},
	\begin{equation}\label{eq:contact-tau-bound}
		0<\tau_j=-\ang{\nu_j}{R}\leq r_0^{-1}|R|\leq C(n,r_0)\scal.
	\end{equation}
	Similarly, using \eqref{eq:wedge-components} and \eqref{eq:curvature-contractions}, we obtain
	\begin{equation}\label{eq:contact-correction-bound}
		\left|\ang{\nu_j}{\Ric(R)\wedge g}\right|
		\leq r_0^{-1}|\Ric(R)\wedge g|
		\leq C(n,r_0)\scal.
	\end{equation}
	Using \eqref{eq:contact-tau-bound} and \eqref{eq:contact-correction-bound} in \eqref{eq:key-contact} and dropping the nonnegative term $\alpha^2\scal$ on the left, we find
	\begin{equation}\label{eq:contact-scale-control}
		\alpha(1-\alpha)f(x_j)\leq C\bigl(1+\scal(x_j)\bigr),
	\end{equation}
	where $C=C(n,r_0)>0$ is independent of $j$ and $\alpha$. Since $\alpha$ is fixed and $f(x_j)>j$ by Lemma~\ref{lem:barrier-contacts}(\ref{item:barrier-maximizer}), \eqref{eq:contact-scale-control} implies
	\begin{equation}\label{eq:contact-scale-bounds}
		\scal(x_j)\longrightarrow\infty.
	\end{equation}
	By \eqref{eq:shrinker-potential-bounds} and \eqref{eq:contact-scale-control},
	\begin{equation}\label{eq:contact-ratio-bounds}
		1\leq\frac{f(x_j)}{\scal(x_j)}
		\leq\frac{C}{\alpha(1-\alpha)}\left(1+\frac{1}{\scal(x_j)}\right).
	\end{equation}
	By \eqref{eq:contact-scale-bounds} and \eqref{eq:contact-ratio-bounds}, the ratio is bounded. Passing to a subsequence proves \eqref{eq:ratio-A}.

	\noindent\textup{(\ref{item:contact-limit-normal})}\enspace Set
	\[
		T_j=\frac{R(x_j)}{\scal(x_j)}.
	\]
	By Proposition~\ref{prop:pointwise-interior} and \eqref{eq:weak-pic-curvature-bound}, $T_j\in C_0$, $\scal(T_j)=1$, and $|T_j|\leq C(n)$. Choose an orthonormal frame at each $x_j$ to represent $T_j$ and $\nu_j$ in $S_B^2(\mathfrak{so}(n))$. By \eqref{eq:contact-normalized-normal}, we may pass to a further subsequence in \eqref{eq:ratio-A} along which $T_j\to T_\alpha\in C_0$ and $\nu_j\to\nu_\alpha$, with $\scal(T_\alpha)=1$ and $\ang{\nu_\alpha}{I}=1$.

	Fix any $U\in C_0$ and $\delta>0$. Since $I\in\operatorname{int}C_0$, we have $U+\delta I\in\operatorname{int}C_0$. Applying Proposition~\ref{prop:cone-compact-entry} to the compact set $\{U+\delta I\}$ and using $b_j\downarrow0$, we see that $U+\delta I\in C(b_j)$ for all sufficiently large $j$. Thus by \eqref{eq:inward-normal-support} and \eqref{eq:contact-normalized-normal},
	\begin{equation}\label{eq:contact-eventual-entry}
		0\leq\ang{\nu_j}{U+\delta I}=\ang{\nu_j}{U}+\delta.
	\end{equation}
	Letting first $j\to\infty$ and then $\delta\downarrow0$, we obtain
	\begin{equation}\label{eq:limit-normal-nonnegative}
		\ang{\nu_\alpha}{U}\geq0 \qquad\text{for every }U\in C_0.
	\end{equation}

	Taking $U=T_\alpha$ in \eqref{eq:limit-normal-nonnegative} and using \eqref{eq:contact-tau-bound}, we find
	\begin{equation}\label{eq:contact-limit-pairing}
		0\leq\ang{\nu_\alpha}{T_\alpha}=\lim_{j\to\infty}\ang{\nu_j}{T_j}
		=-\lim_{j\to\infty}\frac{\tau_j(x_j)}{\scal(x_j)}\leq0.
	\end{equation}
	Thus $\ang{\nu_\alpha}{T_\alpha}=0$ and $\tau_j(x_j)/\scal(x_j)\to0$. Since $\ang{\nu_\alpha}{T_\alpha-\delta I}=-\delta<0$ for every $\delta>0$, \eqref{eq:limit-normal-nonnegative} implies $T_\alpha\in\partial C_0$. By \eqref{eq:inward-normal-support}, $\nu_\alpha$ is a normalized inward normal to $C_0$ at $T_\alpha$.

	Finally, dividing \eqref{eq:key-contact} by $\scal(x_j)$ and letting $j\to\infty$ using $\nu_j\to\nu_\alpha$, \eqref{eq:ratio-A}, \eqref{eq:contact-limit-curvature}, and \eqref{eq:contact-limit-pairing}, we obtain
	\[
		4\ang{\nu_\alpha}{\Ric(T_\alpha)\wedge g}\geq \alpha^2+\alpha(1-\alpha)\Lambda_\alpha
		\geq \alpha^2+\alpha(1-\alpha)=\alpha.
	\]
	The last inequality uses $\Lambda_\alpha\geq1$.
\end{proof}

\subsection{Rescaling and convergence to a steady soliton}\label{subsec:smooth}

By Lemma~\ref{lem:cone-contacts}, the scalar curvature at the contact points tends to infinity, while $f/\scal$ converges to a finite limit. We now use these two facts to establish local estimates for the rescaled metrics.

\begin{lemma}\label{lem:scaled-curvature}
	Let $(M^n,g,f)$ be a connected, complete, weakly PIC gradient shrinking Ricci soliton, where $n\geq5$, and suppose the potential $f$ satisfies \eqref{eq:shrinker-normalization}. Let $x_j$ be a sequence of points such that
	\begin{equation}\label{eq:steady-sequence-hypotheses}
		\scal(x_j)\longrightarrow\infty,\qquad
		\frac{f(x_j)}{\scal(x_j)}\longrightarrow\Lambda\in[1,\infty).
	\end{equation}
After removing finitely many terms, we may assume $\scal(x_j)>0$. Set $g_j=\scal(x_j)g$ and $u_j=f-f(x_j)$. Then the following hold.
	\begin{enumerate}
		\renewcommand{\theenumi}{\roman{enumi}}
		\renewcommand{\labelenumi}{\textup{(\theenumi)}}
		\item\label{item:scaled-potential} For every fixed $R_0>0$, $f/\scal(x_j)$ converges uniformly to $\Lambda$ on $B_{g_j}(x_j,R_0)$.
		\item\label{item:scaled-curvature} For every fixed $R_0>0$, the curvature of the self-similar Ricci flow with time-zero metric $g_j$ is uniformly bounded on
		$B_{g_j}(x_j,R_0)\times[-1,0]$. In particular, the curvature tensor of $g_j$ and all its covariant derivatives are uniformly bounded on $B_{g_j}(x_j,R_0)$.
	\end{enumerate}
\end{lemma}

\begin{proof}
	\noindent\textup{(\ref{item:scaled-potential})}\enspace Under the rescaling $g_j=\scal(x_j)g$, the soliton equation \eqref{eq:gradient-soliton} becomes
	\begin{equation}\label{eq:scaled-sol}
		\Ric_{g_j}+\nabla^2_{g_j}u_j=\frac{g_j}{2\scal(x_j)}.
	\end{equation}
	The normalization identity \eqref{eq:shrinker-normalization} becomes
	\begin{equation}\label{eq:scaled-potential-identity}
		\scal_{g_j}+|\nabla_{g_j}u_j|^2=\frac{f}{\scal(x_j)}.
	\end{equation}
	For $y\in B_{g_j}(x_j,R_0)$, it follows from \eqref{eq:shrinker-root-lipschitz} that
	\[
		\bigl|\sqrt{f(y)}-\sqrt{f(x_j)}\bigr|\leq\frac{1}{2} d_g(x_j,y)
		\leq\frac{R_0}{2\sqrt{\scal(x_j)}}.
	\]
	Multiplying by $\sqrt{f(y)}+\sqrt{f(x_j)}$ and using the same bound for $\sqrt{f(y)}-\sqrt{f(x_j)}$, we obtain
	\begin{equation}\label{eq:scaled-potential-bounds}
		|u_j(y)|\leq R_0\sqrt{\frac{f(x_j)}{\scal(x_j)}}+\frac{R_0^2}{4\scal(x_j)}.
	\end{equation}
	By \eqref{eq:steady-sequence-hypotheses}, the bound in \eqref{eq:scaled-potential-bounds} is uniform in $j$. Thus
	\begin{equation}\label{eq:scaled-potential-convergence}
		\sup_{B_{g_j}(x_j,R_0)}\left|\frac{f}{\scal(x_j)}-\Lambda\right|
		\leq\frac{\sup_{B_{g_j}(x_j,R_0)}|u_j|}{\scal(x_j)}
		+\left|\frac{f(x_j)}{\scal(x_j)}-\Lambda\right|\longrightarrow0.
	\end{equation}
	Moreover, \eqref{eq:scaled-potential-identity} implies $|\nabla_{g_j}u_j|^2\leq f/\scal(x_j)$, so the gradients are uniformly bounded as well.

	\noindent\textup{(\ref{item:scaled-curvature})}\enspace Let $g(t)$ be the self-similar flow in \eqref{eq:soliton-self-similar-flow} with $\lambda=\frac{1}{2}$. Set $\Phi_{j,t}=\Phi_{t/\scal(x_j)}$. Parabolic rescaling gives the Ricci flow with $g_j(0)=g_j$,
	\begin{equation}\label{eq:contact-scaled-flow}
		g_j(t)=\scal(x_j)\,g\left(\frac{t}{\scal(x_j)}\right)
		=\bigl(\scal(x_j)-t\bigr)\Phi_{j,t}^*g,
		\qquad t<\scal(x_j).
	\end{equation}
	Since $\Phi_s$ is generated by $(1-s)^{-1}\nabla_g f$, the chain rule gives
	\begin{equation}\label{eq:contact-potential-flow}
		\frac{\dd}{\dd t}f(\Phi_{j,t}(y))
		=\frac{|\nabla_g f|^2(\Phi_{j,t}(y))}{\scal(x_j)-t}\geq0.
	\end{equation}
Since $\Phi_{j,0}=\mathrm{id}$, it follows from \eqref{eq:shrinker-potential-bounds} and \eqref{eq:contact-potential-flow} that for $-1\leq t\leq0$,
	\[
		\scal_g(\Phi_{j,t}(y))\leq f(\Phi_{j,t}(y))\leq f(y).
	\]
	By \eqref{eq:contact-scaled-flow} and \eqref{eq:weak-pic-curvature-bound}, we obtain
	\begin{equation}\label{eq:local-parabolic-bound}
		\begin{aligned}
			|R_{g_j(t)}|(y)
			&=\frac{|R_g|(\Phi_{j,t}(y))}{\scal(x_j)-t}\\
			&\leq C(n)\frac{\scal_g(\Phi_{j,t}(y))}{\scal(x_j)-t}
			\leq C(n)\frac{f(y)}{\scal(x_j)} .
		\end{aligned}
	\end{equation}
	By \eqref{eq:scaled-potential-convergence}, the right-hand side of \eqref{eq:local-parabolic-bound} is uniformly bounded on $B_{g_j}(x_j,R_0+2)$. On this ball, the Ricci flow equation implies that for $-1\leq t\leq0$ and $v\neq0$,
	\[
		\left|\frac{\partial}{\partial t}\log\bigl(g_j(t)(v,v)\bigr)\right|
		=\frac{2|\Ric_{g_j(t)}(v,v)|}{g_j(t)(v,v)}
		\leq 2|\Ric_{g_j(t)}|\leq C.
	\]
	Integration in time shows that
	\begin{equation}\label{eq:local-flow-metric-comparison}
		e^{-C}g_j(0)\leq g_j(t)\leq e^C g_j(0),\qquad -1\leq t\leq0 .
	\end{equation}
Fix $y\in B_{g_j}(x_j,R_0)$. Up to its first exit from $B_{g_j}(x_j,R_0+2)$, any curve starting at $y$ and leaving this ball has $g_j(0)$-length at least $2$. By \eqref{eq:local-flow-metric-comparison}, the same segment has $g_j(t)$-length at least $2e^{-C/2}$. Hence
	\begin{equation}\label{eq:local-flow-ball-inclusion}
		B_{g_j(t)}(y,e^{-C/2})\subset B_{g_j(0)}(x_j,R_0+2)
		\qquad(-1\leq t\leq0).
	\end{equation}
	By \eqref{eq:local-flow-ball-inclusion} and \eqref{eq:local-parabolic-bound}, the curvature is uniformly bounded on $B_{g_j(t)}(y,e^{-C/2})$ for $-1\leq t\leq0$. Shi's local derivative estimates \cite{Shi}  therefore imply that for every integer $m\geq1$,
	\begin{equation}\label{eq:scaled-shi-bound}
		\sup_{B_{g_j}(x_j,R_0)}|\nabla_{g_j}^m R_{g_j}|_{g_j}
		\leq C_m(n,R_0,\Lambda)
	\end{equation}
	for all sufficiently large $j$.
\end{proof}

Combining the curvature bounds in Lemma~\ref{lem:scaled-curvature} with the volume lower bound of Li--Wang, we obtain a positive lower bound for the injectivity radius at the basepoint and hence a smoothly convergent subsequence.

\begin{lemma}\label{lem:steady-limit}
	Under the hypotheses and notation of Lemma~\ref{lem:scaled-curvature}, the blow-up sequence has the following properties.
	\begin{enumerate}
		\renewcommand{\theenumi}{\roman{enumi}}
		\renewcommand{\labelenumi}{\textup{(\theenumi)}}
		\item\label{item:steady-limit-sol} A subsequence of $(M,g_j,u_j,x_j)$ converges smoothly to a connected complete nonflat gradient steady soliton $(Y,g_Y,u,p)$ satisfying
		\begin{equation}\label{eq:steady-limit-equation}
			\Ric_{g_Y}+\nabla^2_{g_Y}u=0.
		\end{equation}
		The limiting potential satisfies
		\begin{equation}\label{eq:steady-limit-identities}
			\scal_{g_Y}+|\nabla_{g_Y}u|^2=\Lambda,\qquad
			\scal_{g_Y}(p)=1,\qquad u(p)=0.
		\end{equation}
		\item\label{item:steady-limit-curvature} The limit is weakly PIC and satisfies both $\Ric_2\geq0$ and $|R_{g_Y}|\leq C(n)\Lambda$.
		\item\label{item:steady-limit-volume} The limit $(Y,g_Y)$ satisfies the volume estimate \eqref{eq:limit-volume}. In particular, there exists a constant $\kappa>0$ depending only on the dimension and the entropy of the original shrinking soliton such that $(Y,g_Y)$ is \emph{$\kappa$-noncollapsed at all curvature scales}. That is, for any $y\in Y$ and $r>0$,
		\begin{equation}\label{eq:noncollapsed}
			\sup_{B_{g_Y}(y,r)}|R_{g_Y}|\leq r^{-2}
			\quad\Longrightarrow\quad \vol_{g_Y}B_{g_Y}(y,r)\geq\kappa r^n.
		\end{equation}
	\end{enumerate}
\end{lemma}

\begin{proof}
	\noindent\textup{(\ref{item:steady-limit-sol})}\enspace Applying the volume estimate of Li--Wang \cite[Theorem~9.2]{LW} to $B_g(y,r/\sqrt{\scal(x_j)})$ and rescaling by $g_j=\scal(x_j)g$, we obtain for every $y\in M$ and $r>0$
	\begin{equation}\label{eq:contact-scaled-volume}
		\vol_{g_j} B_{g_j}(y,r)\geq
		c(n)e^{\boldsymbol\mu}r^n
		\bigl(1+r^2\sup_{B_{g_j}(y,r)}\scal_{g_j}\bigr)^{-n/2},
	\end{equation}
	where $\boldsymbol\mu$ is the entropy of the original shrinking soliton at scale one. By Lemma~\ref{lem:scaled-curvature}(\ref{item:scaled-curvature}), $\sup_{B_{g_j}(x_j,1)}\scal_{g_j}\leq C$ for some $C$ independent of $j$. Taking $y=x_j$ and $r=1$ in \eqref{eq:contact-scaled-volume}, we find
	\begin{equation}\label{eq:scaled-base-volume}
		\vol_{g_j}B_{g_j}(x_j,1)\geq c(n)e^{\boldsymbol\mu}(1+C)^{-n/2}>0 .
	\end{equation}
	The curvature bound on the unit ball and \eqref{eq:scaled-base-volume} give $\inf_j\inj_{g_j}(x_j)>0$ by the Cheeger--Gromov--Taylor estimate \cite{CGT}. Together with \eqref{eq:scaled-shi-bound}, this allows us to apply the pointed Riemannian compactness theorem. After passing to a subsequence, we obtain a connected complete limit $(Y,g_Y,p)$ and embeddings $\Psi_j$ realizing the pointed smooth convergence.

	Given a compact set $K\subset Y$, take $R_0>0$ such that $K\subset B_{g_Y}(p,R_0)$. For large $j$, the embeddings are defined on the closed ball of radius $R_0$ about $p$. Comparing lengths along minimizing geodesics from $p$ to $y\in K$, we find
	\[
		d_{g_j}(x_j,\Psi_j(y))\leq (1+o(1))d_{g_Y}(p,y)\leq 2R_0.
	\]

	By \eqref{eq:scaled-potential-bounds}, \eqref{eq:scaled-potential-identity}, and \eqref{eq:scaled-potential-convergence}, both $u_j$ and its gradient are uniformly bounded on $B_{g_j}(x_j,2R_0)$. Taking covariant derivatives in \eqref{eq:scaled-sol}, we obtain
	\[
		\nabla_{g_j}^2u_j=\frac{g_j}{2\scal(x_j)}-\Ric_{g_j},\qquad
		\nabla_{g_j}^{m+2}u_j=-\nabla_{g_j}^m\Ric_{g_j}\quad(m\geq1).
	\]
	By \eqref{eq:scaled-shi-bound}, all covariant derivatives of $u_j$ are uniformly bounded on this ball. Passing to a diagonal subsequence along a compact exhaustion of $Y$, we have
	\begin{equation}\label{eq:pointed-soliton-convergence}
		\Psi_j(p)=x_j,\qquad
		\Psi_j^*g_j\longrightarrow g_Y,\qquad
		\Psi_j^*u_j\longrightarrow u
		\quad\text{smoothly on compact sets}.
	\end{equation}
	Pull back \eqref{eq:scaled-sol} and \eqref{eq:scaled-potential-identity} by $\Psi_j$. By \eqref{eq:steady-sequence-hypotheses} and \eqref{eq:scaled-potential-convergence}, the right-hand sides converge uniformly on compact sets to $0$ and $\Lambda$, respectively. Passing to the limit using \eqref{eq:pointed-soliton-convergence} gives \eqref{eq:steady-limit-equation} and the first identity in \eqref{eq:steady-limit-identities}. Since $\scal_{g_j}(x_j)=1$ and $u_j(x_j)=0$, we have $\scal_{g_Y}(p)=1$ and $u(p)=0$. In particular, the limit is nonflat.
	
	\noindent\textup{(\ref{item:steady-limit-curvature})}\enspace By Lemma~\ref{lem:ric2}(\ref{item:ric2-weak}), the original metric satisfies $\Ric_2\geq0$, so $R_g\in C_0$. Since $C_0$ is a closed $O(n)$-invariant cone, the condition is preserved under positive rescaling and smooth convergence. Thus $R_{g_Y}\in C_0$. By \eqref{eq:weak-pic-curvature-bound} and \eqref{eq:steady-limit-identities},
	\[
		|R_{g_Y}|\leq C(n)\scal_{g_Y}
		=C(n)(\Lambda-|\nabla u|^2)\leq C(n)\Lambda.
	\]
	
	\noindent\textup{(\ref{item:steady-limit-volume})}\enspace Fix $y\in Y$ and $0<s<r$, and take $j$ large enough that $\Psi_j$ is defined on a neighborhood of $\overline B_{g_Y}(y,r)$. Set $y_j=\Psi_j(y)$. By \eqref{eq:pointed-soliton-convergence}, $\Psi_j^*g_j\to g_Y$ smoothly on the compact ball $\overline B_{g_Y}(y,r)$. Any curve from $y_j$ leaving $\Psi_j(B_{g_Y}(y,r))$ has $g_j$-length at least $(1-o(1))r$ up to its first exit, since the pullback of this segment has $g_Y$-length at least $r$. Thus for all sufficiently large $j$,
	\begin{equation}\label{eq:limit-ball-inclusion}
		B_{g_j}(y_j,s)\subset\Psi_j(B_{g_Y}(y,r)).
	\end{equation}
	By \eqref{eq:limit-ball-inclusion}, the supremum of $\scal_{g_j}$ on $B_{g_j}(y_j,s)$ is at most that of $\scal_{\Psi_j^*g_j}$ on $B_{g_Y}(y,r)$. Since the exponent in \eqref{eq:contact-scaled-volume} is negative, we obtain
	\begin{equation}\label{eq:limit-volume-comparison}
		\begin{aligned}
			\vol_{\Psi_j^*g_j} B_{g_Y}(y,r)
			&\geq \vol_{g_j} B_{g_j}(y_j,s)\\
			&\geq c(n)e^{\boldsymbol\mu}s^n
			\left(1+s^2\sup_{B_{g_Y}(y,r)}\scal_{\Psi_j^*g_j}\right)^{-n/2}.
		\end{aligned}
	\end{equation}
	The volume forms and scalar curvatures of $\Psi_j^*g_j$ converge uniformly on $\overline B_{g_Y}(y,r)$. Letting first $j\to\infty$ and then $s\uparrow r$ in \eqref{eq:limit-volume-comparison}, we conclude that
	\begin{equation}\label{eq:limit-volume}
		\vol_{g_Y}B_{g_Y}(y,r)\geq c(n)e^{\boldsymbol\mu}r^n
		\bigl(1+r^2\sup_{B_{g_Y}(y,r)}\scal_{g_Y}\bigr)^{-n/2}.
	\end{equation}
	If $|R_{g_Y}|\leq r^{-2}$ on $B_{g_Y}(y,r)$, then by \eqref{eq:scalar-contraction-bound},
	\[
		r^2\sup_{B_{g_Y}(y,r)}\scal_{g_Y}
		\leq\sqrt{2n(n-1)}\,r^2\sup_{B_{g_Y}(y,r)}|R_{g_Y}|\leq\sqrt{2n(n-1)}.
	\]
	Substitution into \eqref{eq:limit-volume} proves the volume lower bound required in \eqref{eq:noncollapsed},
	\begin{equation}\label{eq:uniform-limit-kappa}
		\vol_{g_Y}B_{g_Y}(y,r)\geq \kappa r^n,\qquad
		\kappa=c(n)e^{\boldsymbol\mu}\bigl(1+\sqrt{2n(n-1)}\bigr)^{-n/2}>0 .
	\end{equation}
	Thus $\kappa$ depends only on the dimension and the entropy of the original shrinking soliton. It is independent of the sequence of points and the limiting parameter $\Lambda$.
	Since all time slices of the associated steady Ricci flow are isometric, \eqref{eq:noncollapsed} holds on every time slice. Applying it on the final time slice of a parabolic neighborhood gives $\kappa$-noncollapsing of the flow.
\end{proof}

For each fixed $\alpha\in(\frac{1}{2},1)$, Lemmas~\ref{lem:cone-contacts} and~\ref{lem:steady-limit} show that blowing up along the sequence of contact points produces a steady soliton. In the next subsection we will select an orthonormal four-frame of zero isotropic curvature at its basepoint so that the trace of the Ricci tensor on the corresponding four-plane tends to $1$ as $\alpha\uparrow1$.

\subsection{The equality case in the limit}\label{subsec:equality}

To show that the trace of the Ricci tensor on the four-plane tends to $1$, we use \eqref{eq:Da} to bound it below by $\alpha$. For the upper bound of $1$, it suffices to show that the Ricci tensor has nonnegative trace on the orthogonal complement. For $n\geq6$, this upper bound follows directly from $\Ric_2\geq0$ and \eqref{eq:ricci-k-from-two}. When $n=5$, the orthogonal complement is only one-dimensional, and we use the four-frame of zero isotropic curvature to prove nonnegativity of the sectional curvature.

For a connected complete gradient steady soliton $(M,g,u)$, taking $\lambda=0$ and $f=u$ in \eqref{eq:soliton-constant}, we obtain Hamilton's identity  \cite{HamiltonFormation}
\begin{equation}\label{eq:steady-constant}
	\scal+|\nabla u|^2=\Lambda,\qquad \Lambda\text{ constant}.
\end{equation}
In this case \eqref{eq:soliton-scalar-drift} reduces to
\begin{equation}\label{eq:steady-scalar-drift}
	\Delta_u\scal=-2|\Ric|^2\leq0.
\end{equation}
Taking $\lambda=0$ in \eqref{eq:soliton-self-similar-flow}, we see that every complete gradient steady Ricci soliton generates an eternal solution to the Ricci flow given by
\begin{equation}\label{eq:steady-flow}
	g(t)=\Phi_t^*g,\qquad t\in\RR,
\end{equation}
where $\Phi_t$ is the flow generated by $\nabla u$. In particular, all time slices are isometric.

When the universal cover is reducible, we can apply curvature estimates separately to the ancient solutions generated by its factors.

\begin{lemma}\label{lem:reducible-sectional}
	Let $(Y^n,g_Y,u)$ be a connected, complete, weakly PIC gradient steady Ricci soliton, where $n\geq5$. If its universal cover splits isometrically as a product of two positive-dimensional factors, then $Y$ has nonnegative sectional curvature.
\end{lemma}

\begin{proof}
	Lift the metric and the potential to the universal cover $\widetilde Y=P_1\times P_2$. Identify each factor $P_i$ with a slice through a fixed point of $\widetilde Y$. Since the slices are totally geodesic, the product curvature formula gives
	\[
		\Ric_{P_i}+\nabla_{P_i}^2(u|_{P_i})=(\Ric+\nabla^2u)|_{TP_i}=0.
	\]
	Thus each factor is a complete gradient steady Ricci soliton. Restricting its flow \eqref{eq:steady-flow} to $t<1$ and shifting time by $-1$, we obtain an ancient solution on $(-\infty,0)$ with the original metric at time $-1$.

	If $\dim P_i\geq4$, restrict the product curvature tensor to $TP_i\oplus\RR v$, where $v$ is a unit vector tangent to the other factor. It follows that $P_i\times\RR$ is weakly PIC. Hence $P_i$ is weakly $\mathrm{PIC}_1$, as is every time slice of its flow. If $P_i$ is nonflat, Li--Ni \cite[Proposition~6.2]{LiNi} show that it is weakly $\mathrm{PIC}_2$. Taking $\lambda=\mu=0$ in \eqref{eq:J}, we obtain $R_{1313}\geq0$. The flat case is immediate.

	In dimensions two and three, nonnegative sectional curvature follows from Chen \cite[Corollaries~2.4 and~2.5]{BChen}, since in dimension two it is equivalent to nonnegative scalar curvature. A one-dimensional factor is flat.

	Thus for any orthonormal pair $X=(X_1,X_2)$ and $Z=(Z_1,Z_2)$ in the product,
	\[
		R(X,Z,X,Z)=R_1(X_1,Z_1,X_1,Z_1)+R_2(X_2,Z_2,X_2,Z_2)\geq0,
	\]
	where $R_i$ denotes the curvature tensor of $P_i$. Hence $Y$ has nonnegative sectional curvature.
\end{proof}

In dimension five, the existence of a four-frame of zero isotropic curvature forces the universal cover to split.

\begin{lemma}\label{lem:steady-null-frames}
	Let $(Y^5,g,u)$ be a connected, complete, nonflat, weakly PIC gradient steady Ricci soliton. If there is an orthonormal four-frame of zero isotropic curvature at some point, then $Y$ has nonnegative sectional curvature.
\end{lemma}

\begin{proof}
	By Lemma~\ref{lem:reducible-sectional}, it suffices to show that the universal cover is reducible. Suppose, to the contrary, that the universal cover is irreducible. By \eqref{eq:weak-pic-curvature-bound} and \eqref{eq:steady-constant},
	\[
		|R|\leq C(5)\scal\leq C(5)\Lambda.
	\]
	If $\scal$ vanished anywhere, the strong minimum principle applied to \eqref{eq:steady-scalar-drift} would give $\scal\equiv0$ and hence $R\equiv0$. Thus $\scal>0$.

	If the metric were locally symmetric, $\scal$ would be constant and \eqref{eq:steady-scalar-drift} would give $\Ric\equiv0$, a contradiction. In dimension five, the Berger--Simons theorem \cite[Chapter~10]{Besse} therefore implies that the restricted holonomy group is $SO(5)$.

	The flow \eqref{eq:steady-flow} is weakly PIC on $[-1,1]$. By the strong maximum principle of Brendle--Schoen \cite[Propositions~4 and~5 and the proof of Proposition~8]{BrendleSchoen}, parallel transport at time zero preserves the set of orthonormal four-frames of zero isotropic curvature. Although Proposition~8 is stated in the compact setting, the differential inequality in its proof is local, and its coefficients are bounded on relatively compact space-time neighborhoods. For noncompact $Y$, we cover the horizontal lift of any compact path segment by finitely many such neighborhoods in the frame bundle and apply the local maximum principle successively along the lift.

	Let $p$ be a point at which some orthonormal four-frame has zero isotropic curvature. Since the restricted holonomy group $SO(5)$ acts transitively on orthonormal four-frames at $p$, we have
	\[
		Z_{1,1}(R(p);F)=0
	\]
	for every such frame $F$. Thus both $R(p)$ and $-R(p)$ are weakly PIC, so $\scal(p)=0$, contradicting $\scal>0$.
\end{proof}

To obtain a curvature bound uniform in $\alpha$, we first select a four-frame of zero isotropic curvature on the steady limit for fixed $\alpha$ and use the estimate for the trace of the Ricci tensor on the corresponding four-plane to control $\Lambda_\alpha$. We then let $\alpha\uparrow1$ and select a diagonal sequence of points on the original shrinking soliton.

\begin{proof}[Proof of Proposition~\ref{prop:final-limit}]
	\noindent\textup{(\ref{item:final-geometry})}\enspace Normalize $f$ as in \eqref{eq:shrinker-normalization} and fix $\alpha\in(\frac{1}{2},1)$. By Lemma~\ref{lem:cone-contacts}, the contact points satisfy \eqref{eq:ratio-A}--\eqref{eq:Da} along a subsequence. Since \eqref{eq:ratio-A} implies \eqref{eq:steady-sequence-hypotheses} with $\Lambda=\Lambda_\alpha$, we may apply Lemma~\ref{lem:steady-limit} to obtain a complete nonflat weakly PIC gradient steady Ricci soliton $(Y_\alpha,g_\alpha,u_\alpha,p_\alpha)$ as a pointed smooth limit.

	At $x_j$, use the $g$-orthonormal frame from \eqref{eq:contact-limit-curvature} and multiply its vectors by $\scal(x_j)^{-1/2}$ to obtain a $g_j$-orthonormal frame. With respect to these orthonormal frames, the matrices of the curvature operators satisfy
	\begin{equation}\label{eq:contact-scaled-components}
		R_{g_j}(x_j)=\frac{R_g(x_j)}{\scal(x_j)}.
	\end{equation}
	Pull the rescaled frames back to $T_{p_\alpha}Y_\alpha$ using the embeddings in \eqref{eq:pointed-soliton-convergence}. Since the pulled-back metrics converge to $g_\alpha(p_\alpha)$, a subsequence of the frames converges to an orthonormal frame. In this frame, \eqref{eq:contact-limit-curvature} and \eqref{eq:contact-scaled-components} give $R_{g_\alpha}(p_\alpha)=T_\alpha$.

	Motivated by \eqref{eq:Da}, we perturb $T_\alpha$ so that the perturbed operator lies outside $C_0$ and has two-positive Ricci tensor. By \eqref{eq:C-zero}, it must then violate weak PIC. Set
	\[
		s_t=\alpha^2+\alpha(1-\alpha)\Lambda_\alpha-t,\qquad P_t=s_t I-4\,\Ric(T_\alpha)\wedge g.
	\]
	In what follows, take $0<t<\min\{\alpha-\frac{1}{2},\frac{1}{2(n-2)}\}$. By \eqref{eq:Da}, $s_t\geq \alpha-t>\frac{1}{2}$. Moreover, by \eqref{eq:inward-normal-support} and $\ang{\nu_\alpha}{I}=1$,
	\begin{equation}\label{eq:contact-outward-variation}
		\ang{\nu_\alpha}{T_\alpha+tP_t}
		=t\bigl(s_t-4\ang{\nu_\alpha}{\Ric(T_\alpha)\wedge g}\bigr)
		\leq -t^2<0.
	\end{equation}
	Thus $T_\alpha+tP_t\notin C_0$. On the other hand, for any two-plane $E$, it follows from \eqref{eq:constant-curvature-contractions}, \eqref{eq:wedge-contractions}, and $\scal(T_\alpha)=1$ that
	\begin{equation}\label{eq:active-ricci-trace}
		\begin{aligned}
			\tr_E\Ric(T_\alpha+tP_t)
			&=\bigl(1-2(n-2)t\bigr)\tr_E\Ric(T_\alpha)+t\bigl(2(n-1)s_t-4\bigr)\\
			&\geq t\bigl(2(n-1)s_t-4\bigr)>0.
		\end{aligned}
	\end{equation}
	Here we used $\Ric_2(T_\alpha)\geq0$, $n\geq5$, and $s_t>\frac{1}{2}$. By \eqref{eq:C-zero}, the operator $T_\alpha+tP_t$ must therefore violate weak PIC. Choose an orthonormal four-frame $F_t$ such that $Z_{1,1}(T_\alpha+tP_t;F_t)<0$. From $T_\alpha\in C_0$ and \eqref{eq:wedge-isotropic} we deduce
	\begin{equation}\label{eq:active-pic-trace}
		0\leq Z_{1,1}(T_\alpha;F_t)<-tZ_{1,1}(P_t;F_t)
		=4t\bigl(\tr_{F_t}\Ric(T_\alpha)-s_t\bigr).
	\end{equation}
	As $t\downarrow0$, compactness of the space of orthonormal four-frames allows us to pass to a subsequence with $F_t\to F_\alpha$. Since the traces are bounded on this compact space, the right-hand side of \eqref{eq:active-pic-trace} tends to zero, and $\tr_{F_t}\Ric(T_\alpha)>s_t$. Hence
	\begin{equation}\label{eq:active-frame-at-a}
		Z_{1,1}(T_\alpha;F_\alpha)=0,\qquad
		\tr_{F_\alpha}\Ric(T_\alpha)\geq \alpha^2+\alpha(1-\alpha)\Lambda_\alpha.
	\end{equation}
	To bound the trace of the Ricci tensor on the same four-plane from above, set $V=\operatorname{span}F_\alpha$. When $n\geq6$, by \eqref{eq:ricci-k} and \eqref{eq:ricci-k-from-two},
	\[
		\tr_{V^\perp}\Ric(T_\alpha)\geq\Ric_{n-4}(T_\alpha)\geq\frac{n-4}{2}\Ric_2(T_\alpha)\geq0.
	\]
	When $n=5$, \eqref{eq:active-frame-at-a} and Lemma~\ref{lem:steady-null-frames} imply that $Y_\alpha$ has nonnegative sectional curvature. Thus $\tr_{V^\perp}\Ric(T_\alpha)\geq0$ in either case. Since $\Lambda_\alpha\geq1$ and $\scal(T_\alpha)=1$, it follows from \eqref{eq:active-frame-at-a} that
	\begin{equation}\label{eq:fixed-a-trace-squeeze}
		\begin{aligned}
			\alpha&\leq\alpha^2+\alpha(1-\alpha)\Lambda_\alpha
			\leq\tr_{F_\alpha}\Ric(T_\alpha)\\
			&=1-\tr_{V^\perp}\Ric(T_\alpha)\leq1.
		\end{aligned}
	\end{equation}
	Solving \eqref{eq:fixed-a-trace-squeeze} for $\Lambda_\alpha$, we obtain
	\begin{equation}\label{eq:A-bound}
		1\leq\Lambda_\alpha\leq\frac{1-\alpha^2}{\alpha(1-\alpha)}=\frac{1+\alpha}{\alpha}\leq3.
	\end{equation}
	Thus Lemma~\ref{lem:steady-limit}(\ref{item:steady-limit-curvature}) gives $|R_{g_\alpha}|\leq3C(n)$, and the noncollapsing constant in \eqref{eq:uniform-limit-kappa} is independent of $\alpha$.

	Take $\alpha_i\uparrow1$. In the frames chosen above, regard $T_{\alpha_i}$ and $F_{\alpha_i}$ as curvature operators and orthonormal four-frames on $\RR^n$, respectively. By \eqref{eq:weak-pic-curvature-bound}, $|T_{\alpha_i}|\leq C(n)$ since $\scal(T_{\alpha_i})=1$. By \eqref{eq:A-bound} and compactness of the space of orthonormal four-frames, we may pass to a common subsequence such that
	\begin{equation}\label{eq:joint-algebraic-limit}
		\Lambda_{\alpha_i}\longrightarrow\Lambda,\qquad
		T_{\alpha_i}\longrightarrow T,\qquad F_{\alpha_i}\longrightarrow F.
	\end{equation}
	By \eqref{eq:A-bound}, $1\leq\Lambda\leq2$. Passing to the limit in \eqref{eq:active-frame-at-a} and \eqref{eq:fixed-a-trace-squeeze} by continuity, we find
	\begin{equation}\label{eq:algebraic-frame-equality}
		\scal(T)=1,\qquad Z_{1,1}(T;F)=0,\qquad \tr_F\Ric(T)=1.
	\end{equation}

	To realize $T$ as the curvature operator at the basepoint of a steady soliton, we choose a diagonal sequence on the original shrinking soliton. For each $i$, let $x_j^{(i)}$ be the contact points for $\alpha_i$, with the frames used in \eqref{eq:contact-limit-curvature}. By \eqref{eq:ratio-A} and \eqref{eq:contact-limit-curvature}, we can choose $j(i)$ large enough that $y_i=x_{j(i)}^{(i)}$ satisfies
	\begin{equation}\label{eq:diagonal-point-selection}
		\scal(y_i)>i,\qquad
		\left|\frac{f(y_i)}{\scal(y_i)}-\Lambda_{\alpha_i}\right|<\frac{1}{i},
	\end{equation}
	and, in the chosen frame,
	\begin{equation}\label{eq:diagonal-operator-error}
		\left|\frac{R(y_i)}{\scal(y_i)}-T_{\alpha_i}\right|<\frac{1}{i}.
	\end{equation}
	By \eqref{eq:joint-algebraic-limit} and \eqref{eq:diagonal-point-selection}, $\scal(y_i)\to\infty$ and $f(y_i)/\scal(y_i)\to\Lambda$. Similarly, \eqref{eq:diagonal-operator-error} gives
	\begin{equation}\label{eq:diagonal-operator-limit}
		\left|\frac{R(y_i)}{\scal(y_i)}-T\right|
		\leq\frac{1}{i}+|T_{\alpha_i}-T|\longrightarrow0.
	\end{equation}
	Applying Lemma~\ref{lem:steady-limit} to $(M,\scal(y_i)g,f-f(y_i),y_i)$, we obtain a connected complete weakly PIC gradient steady Ricci soliton $(Y,g_Y,u,p)$ with $\Ric_2\geq0$ and $|R_{g_Y}|\leq C(n)\Lambda\leq2C(n)$. By \eqref{eq:uniform-limit-kappa}, it is noncollapsed at all curvature scales.

	\noindent\textup{(\ref{item:final-frame})}\enspace As in \eqref{eq:contact-scaled-components}, rescale the chosen frames at $y_i$ and pull them back to $T_pY$ using \eqref{eq:pointed-soliton-convergence}. Passing to a subsequence, we obtain an orthonormal frame at $p$ in which $R_{g_Y}(p)=T$ by \eqref{eq:diagonal-operator-limit} and smooth convergence. Under this identification of $\RR^n$ with $T_pY$, the four-frame $F$ in \eqref{eq:algebraic-frame-equality} satisfies \eqref{eq:equality-frame} with $V=\operatorname{span}F$.

	When $n=5$, $\scal(p)=1$ and $Z_{1,1}(R(p);F)=0$, so Lemma~\ref{lem:steady-null-frames} implies that $Y$ has nonnegative sectional curvature.
\end{proof}

\section{Ruling out the steady limit and classifying shrinking solitons}\label{sec:steady-analysis}

By Proposition~\ref{prop:final-limit}, if the global pinching condition fails, the blow-up limit satisfies \eqref{eq:equality-frame}. In this section we rule out this equality case and thus prove the global pinching condition.

\begin{proposition}\label{prop:exclude}
	In dimension $n\geq5$, no gradient steady Ricci soliton satisfies both parts~(\ref{item:final-geometry}) and~(\ref{item:final-frame}) of Proposition~\ref{prop:final-limit}.
\end{proposition}

We first derive an isometric splitting of the universal cover from equality in the estimate for the trace of the Ricci tensor. We then use the four-frame of zero isotropic curvature on the same four-plane to rule out the resulting four-dimensional noncollapsed factor.

\subsection{An isometric splitting theorem}\label{subsec:splitting}

The limiting steady soliton generates a complete eternal solution to the Ricci flow. To prove that the universal cover is reducible, we lift the flow to the universal cover and apply the following result of Li--Ni.

\begin{lemma}[Li--Ni {\cite[Proposition~5.3]{LiNi}}]\label{lem:li-ni-irreducible}
	Let $(M,g(t))_{t\in(-\infty,0)}$ be a complete, simply connected, irreducible, weakly PIC ancient solution to the Ricci flow. Then one of the following holds.
	\begin{enumerate}
		\renewcommand{\theenumi}{\roman{enumi}}
		\renewcommand{\labelenumi}{\textup{(\theenumi)}}
		\item\label{item:li-ni-ric2} The Ricci tensor is two-positive.
		\item\label{item:li-ni-symmetric} Each time slice $(M,g(t))$ is a Riemannian symmetric space.
		\item\label{item:li-ni-kahler} $(M,g(t))$ is a weakly PIC ancient solution to the K\"ahler--Ricci flow with positive definite Ricci tensor.
	\end{enumerate}
\end{lemma}

When $n\geq6$, the trace identity in \eqref{eq:equality-frame} implies $\Ric_2(p)=0$. Together with the steady soliton equation, this rules out all three alternatives in Lemma~\ref{lem:li-ni-irreducible} and thus proves that the universal cover is reducible.

\begin{lemma}\label{lem:equality-splitting}
	Let $n\geq5$ and suppose that $(Y^n,g_Y,u,p)$ satisfies both conclusions of Proposition~\ref{prop:final-limit}, and let $V$ be the four-plane in \eqref{eq:equality-frame}. Then the following hold.
	\begin{enumerate}
		\renewcommand{\theenumi}{\roman{enumi}}
		\renewcommand{\labelenumi}{\textup{(\theenumi)}}
		\item\label{item:split-sectional} $Y$ has nonnegative sectional curvature, and $V^\perp\subset\ker\Ric(p)$.
		\item\label{item:split-parallel} $\ker\Ric$ is a parallel distribution, and the Riemannian universal cover of $Y$ splits isometrically as
		\begin{equation}\label{eq:exclusion-product}
			\widetilde Y=N^k\times\RR^{n-k},\qquad
			\Ric_N>0,\qquad \ker\Ric_{\widetilde Y}=T\RR^{n-k}.
		\end{equation}
		At a lift of $p$, the tangent space of $N$ lies in the lift of $V$, so $1\leq k\leq4$.
	\end{enumerate}
\end{lemma}

\begin{proof}
	\noindent\textup{(\ref{item:split-sectional})}\enspace By \eqref{eq:equality-frame},
	\begin{equation}\label{eq:exclusion-complement-trace}
		\tr_{V^\perp}\Ric(p)=\scal(p)-\tr_V\Ric(p)=0.
	\end{equation}
	When $n\geq6$, we have $\dim V^\perp=n-4\geq2$. By \eqref{eq:ricci-k-from-two} and $\Ric_2\geq0$,
	\begin{equation}\label{eq:orthogonal-ricci-traces}
		0=\tr_{V^\perp}\Ric(p)\geq\Ric_{n-4}(p)
		\geq\frac{n-4}{2}\Ric_2(p)\geq0.
	\end{equation}
	Thus $\Ric_2(p)=0$. Suppose to the contrary that the universal cover is irreducible. Lift the metric and potential to the universal cover. By \eqref{eq:steady-constant} we have $|\nabla u|\leq\sqrt{\Lambda}$, so the lifted steady soliton generates the complete eternal solution to the Ricci flow \eqref{eq:steady-flow}. Each time slice is isometric to the lifted metric and is therefore irreducible and weakly PIC. Restricting to $t<1$ and shifting time by $-1$, we may apply Lemma~\ref{lem:li-ni-irreducible} on $(-\infty,0)$ and consider the original metric at time $-1$.
	
	Parts~(\ref{item:li-ni-ric2}) and~(\ref{item:li-ni-kahler}) both imply $\Ric_2(p)>0$, contradicting \eqref{eq:orthogonal-ricci-traces}. In case~(\ref{item:li-ni-symmetric}), the scalar curvature is constant, so \eqref{eq:steady-scalar-drift} implies $\Ric\equiv0$, contradicting $\scal(p)=1$. Thus the universal cover is reducible. By the de Rham decomposition theorem and Lemma~\ref{lem:reducible-sectional}, $Y$ has nonnegative sectional curvature.

	When $n=5$, nonnegative sectional curvature already follows from Proposition~\ref{prop:final-limit}(\ref{item:final-frame}).

	Hence $\Ric\geq0$. By \eqref{eq:exclusion-complement-trace}, the restriction of $\Ric$ to $V^\perp$ is a positive semidefinite quadratic form of trace zero and therefore vanishes identically. For any $v\in V^\perp$ and $w\in T_pY$, the Cauchy--Schwarz inequality implies
	\[
		|\Ric(v,w)|^2\leq\Ric(v,v)\Ric(w,w)=0.
	\]
	This proves $V^\perp\subset\ker\Ric(p)$.

	\noindent\textup{(\ref{item:split-parallel})}\enspace By part~(\ref{item:split-sectional}), $Y$ has nonnegative sectional curvature and
	\begin{equation}\label{eq:ricci-kernel-dimension}
		\dim\ker\Ric(p)\geq\dim V^\perp=n-4\geq1.
	\end{equation}
	Since the soliton is complete and has nonnegative sectional curvature, the splitting theorem of Guan--Lu--Xu \cite[Theorem~1.1(I)]{GuanLuXu} shows that $\ker\Ric$ is a parallel distribution and the universal cover splits isometrically as $N^k\times\RR^{n-k}$ with $\Ric_N>0$. Hence $\ker\Ric_{\widetilde Y}=T\RR^{n-k}$, proving \eqref{eq:exclusion-product}.

	At a lift $\tilde p$ of $p$, we continue to denote the lifted four-plane by $V$. By part~(\ref{item:split-sectional}),
	\begin{equation}\label{eq:positive-factor-in-fourplane}
		T_{\tilde p}N=(\ker\Ric_{\widetilde Y}(\tilde p))^\perp
		\subset (V^\perp)^\perp=V .
	\end{equation}
	It follows from \eqref{eq:positive-factor-in-fourplane} that $k\leq4$, while $\scal(p)=1$ in \eqref{eq:equality-frame} implies $k\geq1$.
\end{proof}

\subsection{Ruling out the four-dimensional steady Ricci soliton}\label{subsec:exclusion}

By Lemma~\ref{lem:equality-splitting}, we can take the product of the factor with positive Ricci curvature and a suitable Euclidean subspace to obtain a four-dimensional factor whose tangent space at the basepoint is $V$. To rule this out, we use the classification of four-dimensional noncollapsed gradient steady solitons by Cao--Xie.

\begin{lemma}[Cao--Xie {\cite[Corollary~1.2]{CX}}]\label{lem:cx-steady-classification}
	Let $(M^4,g,f)$ be a complete noncompact nonflat $\kappa$-noncollapsed gradient steady Ricci soliton that is weakly PIC. Then one of the following holds.
	\begin{enumerate}
		\renewcommand{\theenumi}{\roman{enumi}}
		\renewcommand{\labelenumi}{\textup{(\theenumi)}}
		\item\label{item:cx-strict-pic} $M$ has PIC and its Ricci tensor is two-positive.
		\item\label{item:cx-bryant-product} $M$ is isometric to a quotient of the product of the three-dimensional Bryant soliton with $\RR$.
	\end{enumerate}
\end{lemma}

We now verify all the hypotheses of Lemma~\ref{lem:cx-steady-classification} for the four-dimensional factor and then use its four-frame of zero isotropic curvature to exclude both alternatives.

\begin{proof}[Proof of Proposition~\ref{prop:exclude}]
	Fix a lift $\tilde p$ of $p$ and write $V$, $F$, and $u$ for the lifted four-plane, frame, and potential, respectively. By Lemma~\ref{lem:equality-splitting}(\ref{item:split-parallel}), $\widetilde Y=N^k\times\RR^{n-k}$ and $T_{\tilde p}N\subset V$. Choose orthonormal coordinates on the Euclidean factor with origin at the Euclidean component of $\tilde p$ so that the first $4-k$ coordinate directions span $V\cap T_{\tilde p}\RR^{n-k}$. Set $N_4=N^k\times\RR^{4-k}$. Then
	\begin{equation}\label{eq:exclusion-four-factor}
		\widetilde Y=N_4\times\RR^{n-4},\qquad T_{\tilde p}N_4=V.
	\end{equation}
	The complete factor $N_4$ is weakly PIC, and by the product curvature formula and \eqref{eq:equality-frame},
	\begin{equation}\label{eq:factor-null-frame}
		\scal_{N_4}(\tilde p)=1,\qquad Z_{1,1}(R_{N_4}(\tilde p);F)=0.
	\end{equation}
	Restricting the lifted steady soliton equation to the totally geodesic factor $N_4$, we obtain
	\begin{equation}\label{eq:factor-steady-equation}
		\Ric_{N_4}+\nabla^2_{N_4}(u|_{N_4})=0.
	\end{equation}
	Taking the trace, we find $\Delta_{N_4}(u|_{N_4})=-\scal_{N_4}\leq0$, with strict inequality at $\tilde p$ by \eqref{eq:factor-null-frame}. If $N_4$ were compact, the restricted potential would attain its minimum and hence be constant by the strong minimum principle, contradicting the strict inequality at $\tilde p$. Thus $N_4$ is noncompact.

	Suppose $|R_{N_4}|\leq r^{-2}$ on $B_{N_4}(z,r)$ and write $\tilde z=(z,0)$. By \eqref{eq:exclusion-four-factor} the same curvature bound holds on $B_{\widetilde Y}(\tilde z,r)$. Let $\pi:\widetilde Y\to Y$ be the covering map. Since $\pi$ is a local isometry and minimizing geodesics lift, it maps this ball onto $B_Y(\pi(\tilde z),r)$, so the image ball satisfies the same curvature bound. The image ball therefore has volume at most that of $B_{\widetilde Y}(\tilde z,r)$, which in turn lies in the product of the two factor balls of radius $r$. Hence by \eqref{eq:noncollapsed},
	\begin{equation}\label{eq:factor-ball-volume}
		\begin{aligned}
			\kappa r^n&\leq\vol B_Y(\pi(\tilde z),r)\\
			&\leq\vol B_{\widetilde Y}(\tilde z,r)\\
			&\leq\omega_{n-4}r^{n-4}\vol B_{N_4}(z,r),
		\end{aligned}
	\end{equation}
	where $\omega_{n-4}$ denotes the volume of the $(n-4)$-dimensional Euclidean unit ball. Thus
	\begin{equation}\label{eq:factor-noncollapsed}
		\vol B_{N_4}(z,r)\geq\frac{\kappa}{\omega_{n-4}}r^4.
	\end{equation}
	By \eqref{eq:steady-flow}, all time slices of the associated eternal flow are isometric to the original metric. Applying \eqref{eq:factor-noncollapsed} on the final time slice of a parabolic neighborhood therefore establishes noncollapsing of the flow.

	Equation \eqref{eq:factor-null-frame} rules out alternative~(\ref{item:cx-strict-pic}) in Lemma~\ref{lem:cx-steady-classification}. By alternative~(\ref{item:cx-bryant-product}), $N_4$ is isometric to a quotient of the product of the three-dimensional Bryant soliton $B$ with $\RR$.

	The three-dimensional Bryant soliton $B$ has positive sectional curvature. Since every bivector in three dimensions is the wedge product of two vectors, the curvature operator of $B$ is positive definite. By the product curvature formula, the curvature operator $R$ of $B\times\RR$ satisfies
	\begin{equation}\label{eq:bryant-product-kernel}
		R\geq0,\qquad \ker R=\{\partial_t\wedge v:v\in TB\},
	\end{equation}
	where $\partial_t$ is the unit tangent vector to the line factor.

	Take any orthonormal four-frame $F'=\{e_1,e_2,e_3,e_4\}$ on $B\times\RR$. Setting $\lambda=\mu=1$ in \eqref{eq:operator-pic}, we have $\zeta=(e_1+\mathrm i e_2)\wedge(e_3+\mathrm i e_4)$, so $\operatorname{Re}\zeta=e_1\wedge e_3-e_2\wedge e_4$ and
	\[
		\operatorname{Re}\zeta\wedge\operatorname{Re}\zeta
		=2e_1\wedge e_2\wedge e_3\wedge e_4\neq0.
	\]
	Every element of the kernel is decomposable and hence has vanishing exterior square. Thus $\operatorname{Re}\zeta\notin\ker R$, and by $R\geq0$,
	\begin{equation}\label{eq:bryant-product-pic}
		\begin{aligned}
			Z_{1,1}(R;F')
			&=\ang{R\zeta}{\bar\zeta}\\
			&=\ang{R\operatorname{Re}\zeta}{\operatorname{Re}\zeta}
			+\ang{R\operatorname{Im}\zeta}{\operatorname{Im}\zeta}\\
			&\geq\ang{R\operatorname{Re}\zeta}{\operatorname{Re}\zeta}>0.
		\end{aligned}
	\end{equation}
	Hence $B\times\RR$ has PIC. Since the quotient map is a local isometry, $N_4$ also has PIC, contradicting \eqref{eq:factor-null-frame}.
\end{proof}

\subsection{Uniform PIC and Proof of the main theorem}\label{sec:classification}

To complete the proof of the main theorem, we use the classification of gradient shrinking Ricci solitons with uniform PIC due to Brendle--Tsiamis.

\begin{lemma}[Brendle--Tsiamis {\cite[Corollary~1.2(ii)]{BT}}]\label{lem:bt-shrinker-classification}
	Let $(M^n,g,f)$ be a connected complete nonflat gradient shrinking Ricci soliton of dimension $n\geq4$. If it is uniformly PIC, then $M$ is isometric to a quotient of the round sphere $\SSph^n$ or of the round cylinder $\SSph^{n-1}\times\RR$.
\end{lemma}

By Lemma~\ref{lem:bt-shrinker-classification} it remains to prove that pointwise PIC implies uniform PIC.

\begin{proposition}\label{prop:uniform-pic}
	Let $(M^n,g,f)$ be a connected complete gradient shrinking Ricci soliton with pointwise PIC, where $n\geq5$. Then there exists $\delta>0$ such that \eqref{eq:uniform-pic} holds throughout the manifold.
\end{proposition}

\begin{proof}
	PIC implies $\scal>0$. By \eqref{eq:minimal-isotropic-curvature}, $Z_{1,1}(R(x))/\scal(x)$ is continuous and positive on $M$. Condition \eqref{eq:uniform-pic} is equivalent to
	\begin{equation}\label{eq:global-pic-ratio}
		\inf_{x\in M}\frac{Z_{1,1}(R(x))}{\scal(x)}>0 .
	\end{equation}
	If $M$ is compact, this infimum is a positive minimum and can be taken as $\delta$ in \eqref{eq:uniform-pic}.

	If $M$ is noncompact, the invariance of \eqref{eq:uniform-pic} under constant rescaling allows us to take $\lambda=\frac{1}{2}$ and normalize the potential as in \eqref{eq:shrinker-normalization}. If \eqref{eq:global-entry-failure} holds, Proposition~\ref{prop:final-limit} produces a steady soliton satisfying both parts of that proposition, in particular \eqref{eq:equality-frame}. This contradicts Proposition~\ref{prop:exclude}. Thus there exists $b\in(0,b(n)]$ such that $R(x)\in C(b)$ for all $x\in M$. By \eqref{eq:first-branch-pic-gap},
	\[
		\inf_{x\in M}\frac{Z_{1,1}(R(x))}{\scal(x)}
		\geq\frac{4(n-1)b^2}{n(1+(n-1)b)^2}>0.
	\]
\end{proof}
\begin{remark}\label{rem:full-pinching-family}
Once we have shown that $R(x)\in C(b)$ for all $x\in M$
	and some fixed $b>0$ (see  
	Proposition~\ref{prop:uniform-pic}), we can alternatively improve pointwise
	PIC to weak $\mathrm{PIC}_1$.
	Following Brendle \cite{BrendleSurgery}, Brendle--Tsiamis
	\cite{BT} joined two families of pinching cones
	to obtain a continuous family pinching weak PIC with
	two-nonnegative Ricci curvature toward weak $\mathrm{PIC}_1$.
	Applying Naff's pinching theorem \cite[Theorem~1.3]{Naff}
	along this family, we obtain weak $\mathrm{PIC}_1$ and hence
	weak $\mathrm{PIC}_2$ by Li--Ni \cite[Proposition~6.2]{LiNi}.
	The classification then follows from
	Naff \cite[Theorem~1.1]{Naff}.
\end{remark}

\begin{proof}[Proof of Theorem~\ref{thm:main}]
	By Proposition~\ref{prop:uniform-pic}, $M$ is uniformly PIC. Since $\scal>0$, $M$ is nonflat. The conclusion follows from Lemma~\ref{lem:bt-shrinker-classification}.
\end{proof}

\medskip
\noindent\textbf{AI disclosure} 
The author used ChatGPT to explore proof strategies and to draft
parts of the proofs. Several years ago, the author tried to prove
the classification directly, either by establishing a pinching
estimate from PIC toward weak $\mathrm{PIC}_1$ or by improving
pointwise PIC to uniform PIC. Difficulties with a direct proof
led the author to consider a proof by contradiction.
Through discussions with ChatGPT, the author eventually
developed a proof by contradiction based on the pinching
cones constructed by Brendle \cite{BrendleSurgery} and
Brendle--Tsiamis \cite{BT}, thereby achieving both goals
(see Proposition~\ref{prop:uniform-pic} and
Remark~\ref{rem:full-pinching-family}).
The author is responsible for verifying all AI-assisted content
and for the accuracy and validity of the entire manuscript.

\providecommand{\MR}[1]{\href{https://mathscinet.ams.org/mathscinet-getitem?mr=#1}{MR#1}}

\begingroup
\raggedright
\bibliographystyle{pic-amsplain-doi}
\bibliography{Pic-soliton-classification}
\endgroup
\end{document}